\documentclass[11pt,reqno]{article}
\usepackage[a4paper,margin=30mm]{geometry}
\usepackage{amsmath,amssymb,amsthm,mathtools,bm}
\usepackage{graphicx,booktabs,enumitem}
\usepackage{tikz}
\usepackage{tikz-cd}
\usepackage[colorlinks=true,linkcolor=blue,citecolor=blue,urlcolor=blue]{hyperref}
\usepackage[nameinlink,capitalise]{cleveref}
\usepackage[backend=biber,
style=numeric,
sorting=nty
]{biblatex}
\usepackage{graphicx}
\usepackage{xcolor}
\usepackage[
  colorinlistoftodos,
  textsize=small
]{todonotes}
\usepackage{kotex}
\usepackage{xspace}

\newtheorem{theorem}{Theorem}[section]
\newtheorem{lemma}[theorem]{Lemma}
\newtheorem{proposition}[theorem]{Proposition}
\newtheorem{corollary}[theorem]{Corollary}
\theoremstyle{definition}
\newtheorem{definition}[theorem]{Definition}
\theoremstyle{remark}
\newtheorem{remark}[theorem]{Remark}
\theoremstyle{definition}
\newtheorem{example}[theorem]{Example}

\usepackage{xcolor}
\usepackage{todonotes}

\newcommand{\needcite}[1][]{%
  \textcolor{red}{\textbf{[CITE%
  \if\relax\detokenize{#1}\relax\else: #1\fi]}}%
}

\newcommand{\prooflater}[1][]{%
  \par\noindent
  \textcolor{orange}{\textbf{[PROOF TO BE ADDED%
  \if\relax\detokenize{#1}\relax\else: #1\fi]}}
  \par
}

\newcommand{\Honeloc}[1]{H^1_{\mathrm{loc}}(#1)}

\newcommand{\Ltwobd}[1]{L^2\!\left(\partial #1\right)}

\newcommand{\support}{\operatorname{supp}}

\newcommand{\abs}[1]{\lvert #1 \rvert}
\newcommand{\norm}[1]{\left\lVert#1\right\rVert}
\newcommand{\innerprod}[2]{\left\langle#1,#2\right\rangle}

\newcommand{\SingleLayerOn}[1]{\mathcal{S}_{\partial #1}}

\newcommand{\KOn}[1]{%
  \mathcal{K}_{\partial #1}%
}

\newcommand{\KstarOn}[1]{%
  \mathcal{K}_{\partial #1}^{*}%
}

\newcommand{\DEcirc}{\mathcal D_E^\circ}
\newcommand{\DE}{\mathcal D_E}
\newcommand{\PE}{\mathcal P_E}
\newcommand{\FE}{\mathcal F_E}

\newcommand{\bdOmega}{\partial\Omega}
\newcommand{\bdOmegareg}{(\partial\Omega)_{\mathrm{reg}}}
\newcommand{\bdOmegasing}{(\partial\Omega)_{\mathrm{sing}}}

\title{Local spectral transfer for the Neumann--Poincar\'e operator}
\author{Younghoon Jung%
\thanks{Independent Researcher, Republic of Korea.
  Email: \texttt{to.younghoon.jung@gmail.com}.}}

\date{\today}

\begin{document}
\maketitle
\begin{abstract}
\emergencystretch=1em
We establish a local spectral transfer principle for the
Neumann--Poincar\'e (NP) operator on bounded domains
$\Omega\subset\mathbb R^d$, $d=2,3$, with connected boundary,
assuming that local Lipschitz regularity fails only on a set
of zero Sobolev $(1,2)$-capacity.
We express the NP operator in terms of the signed
characteristic function
$s_\Omega:=\mathbf{1}_{\mathbb R^d\setminus\Omega}
-\mathbf{1}_\Omega$ and the orthogonal projection onto
a space of gradient fields.
Using this representation, we show that every spectral point
of a blow-up model at $p\in\partial\Omega$ belongs to the
essential spectrum of the NP operator, with a corresponding
singular Weyl sequence whose field energy concentrates at $p$.

As an application, we consider planar cusps of interior angle
zero formed by two regular $C^1$ arcs.
By moving the centers of rescaling along one of the arcs
and rescaling by the gap between them, we obtain an infinite
strip as a blow-up model.
Consequently, the local spectrum at the cusp, the essential
spectrum, and the full spectrum all equal $[-1/2,1/2]$.
\end{abstract}

\medskip

\noindent
\noindent{\footnotesize\textbf{AMS subject classifications.}
47A10, 47G10, 31A10, 31B10\par}

\smallskip

\noindent
\textbf{Key words.}
Neumann--Poincar\'e operator, 
essential spectrum,
blow-up limits, 
single-layer potentials, planar cusps.

\tableofcontents

\section{Introduction}

We study what spectral information about the Neumann–Poincar\'e (NP) operator we can obtain by suitably rescaling a domain near a single boundary point. 
To this end, we establish a local spectral transfer principle. 
By varying the centers and scales of rescaling, we can obtain different blow-up models at the same boundary point, each of which contributes its spectrum to the essential spectrum of the original NP operator. 
As an application, we show how a single planar cusp can determine the entire spectrum.

Let $\Omega\subset\mathbb R^d$, $d=2,3$, be a bounded domain with connected boundary. 
We assume that the set of boundary points at which $\Omega$ fails to be locally Lipschitz has zero Sobolev $(1,2)$-capacity. 
For this class of domains, we extend the energy formulation of single-layer potentials and the NP operator.
We construct a Hilbert space $\mathcal D_E$ of boundary densities 
on which we define the single-layer potential $\mathcal S_{\bdOmega}$ 
and the NP operator $\mathcal K_{\bdOmega}^*$.
The latter is self-adjoint on $\mathcal D_E$ and has norm at most $1/2$.
For Lipschitz domains, our construction recovers the classical density space, the single-layer potential, and the NP operator (Proposition~\ref{prop:identify_classical_theory}).

A blow-up model at a boundary point $p\in\bdOmega$ is a pair $(\Omega_*,\mathcal F_*)$ consisting of a limiting domain and a limiting space of gradient fields obtained along the same sequence of rescalings (see Definition ~\ref{def:blow-up-model}). 
Our main result, the local transfer principle (Theorem~\ref{thm:local_spectral_transfer}),
states that the operator $A_*$ associated with any such model satisfies
\[
\sigma(A_*)\subseteq
\sigma_{\mathrm{loc}}(K_{\bdOmega}^*;p)
\subseteq\sigma_{\mathrm{ess}}(K_{\bdOmega}^*).
\]
The local spectrum $\sigma_{\mathrm{loc}}(K_{\bdOmega}^*;p)$ consists of those $\lambda$ for which there exists a sequence of unit approximate eigenvectors at $\lambda$ whose associated fields concentrate their energy at $p$. 
Such concentration implies weak convergence to zero, 
so that the sequence is a singular Weyl sequence.

At a planar cusp, different choices of centers and scales can lead to different limiting geometries. 
Suppose that two regular $C^1$ arcs form a cusp of interior angle zero at $p\in\bdOmega$. 
After a rigid motion, $p=0$ and the two arcs are given by $y=a(x)$ and $y=b(x)$, 
with $a'(0)=b'(0)=0$ and $a(x)<b(x)$ for small $x>0$.
Under dilations about the origin, 
both arcs approach the positive $x$-axis.
However, by moving the centers along the lower arc and taking the gap $b(x)-a(x)$ as the blow-up scale, 
we obtain the infinite strip $\mathbb R\times(0,1)$ as a blow-up model. 
Since the spectrum of the strip operator is $[-1/2,1/2]$, 
the transfer principle and the norm bound for $\mathcal K_{\bdOmega}^*$ yield (Theorem~\ref{thm:np-cusp-spectrum})
\[
\sigma_{\mathrm{loc}}(\mathcal K_{\bdOmega}^*;p)
=\sigma_{\mathrm{ess}}(\mathcal K_{\bdOmega}^*)
=\sigma(\mathcal K_{\bdOmega}^*)
=[-1/2,1/2].
\]

For planar domains with cusps, the first complete spectral resolution of the NP operator was obtained in \cite{JungLim2023}
for a crescent-shaped domain and a pair of touching disks. 
Using a M\"obius transformation that maps the two touching circles onto parallel lines, 
the authors showed that the spectrum is absolutely continuous on $[-1/2,1/2]$. 
The point of tangency was disregarded in the layer potential formulation since it has measure zero.
In the present work, we allow more general singular sets of zero Sobolev $(1,2)$-capacity. 
The parallel lines arise from a local blow-up at the cusp, 
without any assumption of circular geometry.

Our approach builds on the energy formulation of the NP operator, which goes back to Poincaré’s variational problem (see \cite{KhavinsonPutinarShapiro2007}).
To compare NP operators on different domains under rescaling, 
we pass from boundary densities to gradient fields on $\mathbb R^d$. 
Let $\mathcal P_E$ and $\mathcal F_E$ denote the spaces of single-layer potentials generated by densities in $\DE$ and their gradients, respectively. 
For $\mathbb K\in\{\mathbb R,\mathbb C\}$, 
we have the following commutative diagram of isometric isomorphisms.
\[
\begin{tikzcd}[column sep=1.55em,row sep=2.2em]
 & \mathcal D_E
 \arrow[dl,swap,"\mathcal S_{\bdOmega}"]
 \arrow[dr,"\nabla\mathcal S_{\bdOmega}"] & \\
 \mathcal P_E\subseteq\dot H^1(\mathbb R^d;\mathbb K)
 \arrow[rr,"\nabla"'] & &
 \mathcal F_E\subseteq\mathcal X=L^2(\mathbb R^d;\mathbb K^d)
\end{tikzcd}
\]
For an open set $D\subseteq\mathbb R^d$, 
let $\mathcal H(\partial D)$ denote the space of all elements of $\dot H^1(\mathbb R^d)$ that are harmonic off $\partial D$. 
By Theorem~\ref{thm:intrinsic_space_characterization}, we have
\[
\mathcal P_E=\mathcal H(\bdOmega),
\qquad
\mathcal F_E=\nabla\mathcal H(\bdOmega).
\]
Equivalently, $\mathcal F_E$ consists of all $L^2$ fields that are curl-free in $\mathbb R^d$ and divergence-free off $\bdOmega$ in the distributional sense.

We define the NP operator on $\mathcal D_E$ in terms of the difference between the exterior and interior Dirichlet energies of single-layer potentials. 
Under the above identification, 
it takes the form (Proposition~\ref{prop:field_compression})
\[
A_\Omega=\frac12P_\Omega M_{s_\Omega}\big|_{\mathcal F_E},
\qquad
s_\Omega=\mathbf1_{\mathbb R^d\setminus\Omega}-\mathbf1_\Omega,
\]
where $P_\Omega$ denotes the orthogonal projection of $\mathcal X$ onto $\mathcal F_E$ and $M_{s_\Omega}$ denotes multiplication by $s_\Omega$.
Thus $A_\Omega$ is self-adjoint on $\mathcal F_E$ and has norm at most $1/2$.

A closely related representation of the NP operator as an angle operator 
on the space of single-layer potentials was established for Lipschitz domains in \cite[Theorem~3.9]{PerfektPutinar2014}. 
This approach uses the orthogonal decomposition of the energy space of piecewise harmonic functions into single- and double-layer potentials.
Our formulation avoids introducing the space of double-layer potentials and allows both the multiplication operators and the orthogonal projections to act on the same ambient space $\mathcal X$, 
independently of the domain.

This field representation extends naturally to arbitrary open sets $D\subseteq\mathbb R^d$. In studying the behavior of $A_D$ under rescaling, 
we are thus led to consider the convergence of both the multiplication operators and the orthogonal projections. 
While almost everywhere convergence of the characteristic functions implies strong convergence of the corresponding multiplication operators, 
it does not in general imply strong convergence of the corresponding projections (Example~\ref{example:slit_in_blowup_limit}).
This distinction explains why a blow-up model records both the limiting domain and the limiting space of gradient fields.

We give a geometric criterion that ensures both types of convergence. Let $\Omega_n$ be a sequence of rescaled domains at $p\in\bdOmega$, and let $\Omega_*$ be a locally Lipschitz domain, possibly unbounded. Suppose that for every compact set $K\subseteq\mathbb R^d\setminus\bdOmega_*$,
\[
K\cap\Omega_n=K\cap\Omega_*
\qquad\text{for all sufficiently large }n.
\]
Under this assumption, 
we prove that $P_{\Omega_n}$ converges strongly to $P_{\Omega_*}$ on $\mathcal X$ (Theorem~\ref{thm:convergence_field_spaces_spectral_approximation}). 
In particular, no uniform Lipschitz regularity of the rescaled domains $\Omega_n$ is required.
Consequently,
\[
(\Omega_*,\nabla\mathcal H(\bdOmega_*))
\]
is a blow-up model at $p$ with model operator $A_{\Omega_*}$ (Corollary~\ref{cor:geometric_criterion_for_blow_up_models}).

The proof of the local spectral transfer principle proceeds by transferring approximate eigenvectors of the model operator to the original domain. 
We first project these fields onto the field spaces of the rescaled domains and then pull them back to the original domain. 
By choosing the rescalings appropriately, 
we obtain a singular Weyl sequence whose energy concentrates at the prescribed boundary point.
In this argument, 
no restriction is imposed on the relative rates at which the centers approach the boundary point and the scales tend to zero.
This freedom also allows us to obtain a half-space model at every point $p$ 
in the closure of the locally Lipschitz part of the boundary, 
even when no tangent plane exists at $p$.
Since the half-space operator is zero, 
Proposition~\ref{prop:np-local-lipschtz-spectrum}) yields
\[
0\in\sigma_{\mathrm{loc}}(\mathcal K_{\bdOmega}^*;p).
\]

For smooth planar domains, the NP operator is compact, 
and estimates for the decay of its eigenvalues reflect the regularity of the boundary~\cite{AKM2018Decay,JungLim2020Decay}.
For planar domains with corners, 
spectral bounds in terms of the corner angles were obtained in~\cite{PerfektPutinar2014}. A localization argument in~\cite{PerfektPutinar2017} yields the exact essential spectrum for
$C^2$-smooth curvilinear polygons. 
For a domain with a single corner, 
an alternative approach uses singular Weyl sequences~\cite{BonnetierZhang2019}.
In three dimensions, the essential spectrum on Lipschitz polyhedra is the union of the spectra of the tangent cones at the vertices~\cite{deLeonPerfekt2023}. 
Examples of eigenvalues embedded in the essential spectrum are known in both two and three
dimensions~\cite{LiShipman2019,LiPerfektShipman2022}. 
For a broader account of NP spectral theory and its applications to plasmon resonance,
see~\cite{Kang2022Review}.
A variational formulation of layer potentials and the NP operator on two-sided Sobolev extension domains was developed in \cite{ClaretHinzRozanovaTeplyaev2026}, a framework that excludes sharp inward and outward cusps.

The rest of the paper is organized as follows.
Section~\ref{sec:preliminaries} reviews the classical theory of layer potentials on Lipschitz domains and introduces the homogeneous Sobolev space $\dot H^1(\mathbb R^d)$. 
Section~\ref{sec:geometry_and_localization} describes the geometric assumptions and establishes local properties of single-layer potentials away from the singular set. 
Section~\ref{sec:energy_space_and_np_operator} constructs the density, potential, and field spaces and develops the energy formulation and field representation of the NP operator. 
Section~\ref{sec:local_spectral_transfer} establishes the local spectral transfer principle and the gives a geometric criterion for strong convergence of the field projections.
Section~\ref{sec:application} treats the half-space, wedge, and strip models. 
Section~\ref{sec:conclusion} discusses the choice of rescalings and the role of the limiting field space.

\section{Preliminaries}\label{sec:preliminaries}

We briefly review the classical theory of layer potentials on Lipschitz domains 
and introduce the homogeneous Sobolev space $\dot H^1(\mathbb R^d)$.

\subsection{Layer potentials on Lipschitz domains}
\label{subsec:layer-potential_on_Lipschitz}
Let $\Omega \subset \mathbb{R}^{d}$, $d=2,3$, be a bounded Lipschitz domain with connected boundary.
For $\varphi \in \Ltwobd{\Omega}$, the single-layer potential is defined by
\[
  \mathcal S_{\bdOmega}[\varphi](x)
  =\int_{\bdOmega}\Gamma(x-y)\varphi(y)d\sigma(y),
\qquad \text{a.e. }x\in\mathbb R^d,
\]% 3차원에서 발산하는 예시가 있어서 a.e 없이는 안 됨. 2차원에서는 ok
where $\Gamma$ is the fundamental solution to the Laplacian:
\[
  \Gamma(x) = 
  \begin{cases}
    \displaystyle \frac{1}{2\pi} \log |x|,  & d=2, \\[1ex]
    \displaystyle -\frac{1}{4\pi |x|},  & d=3.
  \end{cases}
\]
The Neumann--Poincar\'e (NP) operator $\KstarOn{\Omega}$ is defined by 
\[
  \KstarOn{\Omega}[\varphi](x) 
  = \mathrm{p.v.}  
  \int_{\bdOmega}\partial_{\nu_x}\Gamma(x-y)\,\varphi(y)\,d\sigma(y),
\qquad \text{for a.e. }x\in\bdOmega.
\]
Here $\nu_x$ is the outward unit normal vector to $\partial \Omega$ at $x$ and  $\operatorname{p.v.}$ denotes the Cauchy principal value.

The operator $\KstarOn{\Omega}$ is bounded on $L^2(\bdOmega)$.
For $\varphi\in L^2(\bdOmega)$, 
the nontangential traces of the single-layer potential 
and its normal derivatives belong to $L^2(\bdOmega)$ and satisfy jump relations~ \cite{Verchota1984}
\begin{equation}\label{eqn:classic_jump_relations}
  \SingleLayerOn{\Omega}[\varphi]\big|^+ 
  = \SingleLayerOn{\Omega}[\varphi]\big|^-, 
  \qquad
  \frac{\partial}{\partial \nu} \SingleLayerOn{\Omega}[\varphi] \bigg|^\pm
  = \left( \pm\frac{1}{2} + \KstarOn{\Omega} \right)[\varphi]
\end{equation}
a.e. on $\bdOmega$.
Here $-$ and $+$ denote the limits from the interior and exterior of $\Omega$, respectively.
We also write $\SingleLayerOn{\Omega}$ for the common boundary trace.

We denote by $\KOn{\Omega}$ the $L^2(\bdOmega)$-adjoint of $\KstarOn{\Omega}$. 
In general, the operator $\KstarOn{\Omega}$ is not symmetric on $L^2(\bdOmega)$ unless $\Omega$ is a disk or a ball (see~\cite{Lim2001Symmetry}).
However, the Plemelj symmetrization principle
\begin{equation}\label{eqn:Plemelj_Symmetrization}
  \SingleLayerOn{\Omega}\KstarOn{\Omega}
=
  \KOn{\Omega}\SingleLayerOn{\Omega}
\end{equation}
allows us to realize $\KOn{\Omega}^*$ as a self-adjoint operator with respect to the inner product introduced below~\cites{KhavinsonPutinarShapiro2007}{PerfektPutinar2014}{AndoKang2016}.

Recall that there exist constants $C_1,C_2>0$ such that
\begin{equation*}
    C_1\|\varphi\|_{H^{-1/2}(\bdOmega)}
    \leq \|\varphi\|_{L^2(\bdOmega)}
    \leq C_2\|\varphi\|_{H^{1/2}(\bdOmega)}
  \end{equation*}

for every $\varphi\in H^{1/2}(\bdOmega)$.
The corresponding embeddings are continuous and dense~\cite[Chapter~3]{McLean2000}.

The following layer-potential operators are bounded~\cite{Costabel1988}:
\[
  \begin{aligned}
&\SingleLayerOn{\Omega}:H^{-1/2}(\bdOmega)\to H^{1/2}(\bdOmega),\\
&\KstarOn{\Omega}:H^{-1/2}(\bdOmega)\to H^{-1/2}(\bdOmega),\\
&\KOn{\Omega}:H^{1/2}(\bdOmega)\to H^{1/2}(\bdOmega).
  \end{aligned}
\]
Moreover, for every $R>0$ there exists $C_R>0$ such that
\begin{equation}\label{eqn:bounded_lipschitz_estimate}
\norm{\SingleLayerOn{\Omega}{\varphi}}_{H^1(B_R)}
\le
C_R\norm{\varphi}_{H^{-1/2}(\bdOmega)},
\qquad
\varphi\in H^{-1/2}(\bdOmega).
\end{equation}

For $\varphi\in H^{-1/2}(\bdOmega)$, 
the two identities in \eqref{eqn:classic_jump_relations} hold in $H^{1/2}(\bdOmega)$ and $H^{-1/2}(\bdOmega)$, respectively, 
in the Sobolev trace sense (see \cite{Costabel1988} and \cite[Theorem~6.11]{McLean2000}).
Since both sides of \eqref{eqn:Plemelj_Symmetrization} are bounded from $H^{-1/2}(\bdOmega)$  to $H^{1/2}(\bdOmega)$,
the identity extends to $H^{-1/2}$ by the density of $L^2(\bdOmega)$.

Let
\[
H^{-1/2}_0(\bdOmega)
:=
\bigl\{
\varphi\in H^{-1/2}(\bdOmega):
\langle\varphi,1\rangle_{-1/2,1/2}=0
\bigr\},
\]
where $\innerprod{\cdot}{\cdot}_{-1/2,1/2}$ denotes the duality pairing between $H^{-1/2}(\bdOmega)$ and $H^{1/2}(\bdOmega)$.
For complex-valued functions, the pairing is linear in the first argument and conjugate-linear in the second.
The interior jump relation in \eqref{eqn:classic_jump_relations} and Green's identity give
\[
  \langle\KstarOn{\Omega}[\varphi],1\rangle_{-1/2,1/2}
    =\frac12\langle\varphi,1\rangle_{-1/2,1/2},
    \qquad \varphi\in H^{-1/2}(\bdOmega).
\]
Thus $H^{-1/2}_0(\bdOmega)$ is invariant under
$\mathcal K_{\bdOmega}^*$.

The form
\[
q(\varphi,\psi)
:=
-\innerprod{\varphi}{\SingleLayerOn{\Omega}[\psi]}_{-1/2,1/2}
\]
defines an inner product $\innerprod{\cdot}{\cdot}_q$ 
on $H^{-1/2}_0(\bdOmega)$ when $d=2$
and on $H^{-1/2}(\bdOmega)$ when $d=3$.
In either case, 
the induced norm $\|\cdot\|_q$ is equivalent
to the $H^{-1/2}(\bdOmega)$ norm \cites{KKLSY2016,deLeonPerfekt2023}.
By the Plemelj symmetrization principle \cite[Eq.~(5.3)]{KangPutinar2018},
$K_{\bdOmega}^*$ is self-adjoint with respect to this inner product.

Let $\varphi\in H^{-1/2}_0(\bdOmega)$ if $d=2$ and $\varphi\in H^{-1/2}(\bdOmega)$ if $d=3$.
For $u=\SingleLayerOn{\Omega}[\varphi]$, 
Green's identity and the jump relations give the following energy identities.
\[
\begin{aligned}
  q(\varphi,\varphi)
  &= \int_{\mathbb R^d} |\nabla u|^2\,dx,\\
  q(K_{\bdOmega}^*\varphi,\varphi)
  &= \frac12\left(
  \int_{\mathbb R^d\setminus\overline\Omega}
  |\nabla u|^2\,dx
  -\int_\Omega |\nabla u|^2\,dx
  \right).
\end{aligned}
\]
It follows that

\begin{equation*}
  \|K_{\bdOmega}^*\varphi\|_q
  \le \frac12\|\varphi\|_q,
  \qquad
  \sigma(K_{\bdOmega}^*)
  \subseteq [-1/2,1/2].
\end{equation*}
In fact, since $\bdOmega$ is connected, the spectrum
of $K_{\bdOmega}^*$ on $H^{-1/2}_0(\bdOmega)$
is contained in $(-1/2,1/2)$
(see \cite{KKLSY2016} for $d=2$ and \cite[Theorem~1]{Costabel2007} for $d=3$).

\subsection{Homogeneous Sobolev spaces}
\label{subsec:homogeneous-sobolev}
For later use, we introduce the homogeneous Sobolev space
\[
\dot H^1(\mathbb R^d)
:=
\left\{
u\in H^1_{\mathrm{loc}}(\mathbb R^d)
:
\nabla u\in L^2(\mathbb R^d;\mathbb R^d)
\right\}/\mathbb R,
\qquad
d=2,3,
\]
equipped with the norm
\begin{equation}
  \label{eqn:dotHone_isometric_norm}
\|u\|_{\dot H^1}
=
\|\nabla u\|_{L^2(\mathbb R^d)}.
\end{equation}
This is a Hilbert space with inner product
\[
\langle u,v\rangle_{\dot H^1}
:=
\int_{\mathbb R^d}\nabla u\cdot\nabla v\,dx.
\]

For $d=3$, each equivalence class in $\dot H^1(\mathbb R^3)$
has a unique $L^6(\mathbb R^3)$ representative $u$ satisfying
\[
\|u\|_{L^6(\mathbb R^3)}
\leq C\|\nabla u\|_{L^2(\mathbb R^3)}
\]
where $6=2d/(d-2)$ is the Sobolev exponent for $d=3$.
Indeed, for any representative $v$, set
\[
m_R:=\frac{1}{|B_R|}\int_{B_R}v\,dx.
\]
By the Sobolev embedding and Poincar\'e inequality on $B_1$, and after scaling, 
we obtain
\[
\|v-m_R\|_{L^6(B_R)}
\leq C\|\nabla v\|_{L^2(B_R)},
\]
where $C$ is independent of $R$.
For $R\geq 1$, restricting the estimate to $B_1$ gives
\[
|B_1|^{1/6}|m_R|
\leq \|v\|_{L^6(B_1)}
+C\|\nabla v\|_{L^2(\mathbb R^3)}.
\]
Since $v\in H^1(B_1)\hookrightarrow L^6(B_1)$ and $\nabla v\in L^2(\mathbb R^3)$,
the right-hand side is finite and independent of $R$.
Thus, we may choose $R_j\to\infty$ such that
$m_{R_j}\to c$ for some $c\in\mathbb R$.
Fatou's lemma then gives
\[
\begin{aligned}
\|v-c\|_{L^6(\mathbb R^3)}
&\leq \liminf_{j\to\infty}
\|v-m_{R_j}\|_{L^6(B_{R_j})}\\
&\leq C\|\nabla v\|_{L^2(\mathbb R^3)}.
\end{aligned}
\]
Thus $u:=v-c$ is the desired representative.
Uniqueness follows since no nonzero constant belongs to $L^6(\mathbb R^3)$.

Throughout, we use the same notation for an equivalence class and its representative whenever no confusion arises.
In dimension three, we use the $L^6$ representative unless otherwise specified.

We next establish an approximation result for finite-energy functions.
\begin{lemma}
\label{lemma:compactly_supported_approximation}
Let $h\in H^1_{\mathrm{loc}}(\mathbb R^d)$ satisfy $\nabla h\in L^2(\mathbb R^d;\mathbb R^d)$. When $d=3$, assume additionally that $h\in L^6(\mathbb R^3)$. Then there exist bounded, compactly supported functions $h_k\in H^1(\mathbb R^d)$ such that
\[
\nabla h_k \longrightarrow \nabla h
\quad\text{in }L^2(\mathbb R^d),
\qquad
h_k \longrightarrow h
\quad\text{in } H^1_{\mathrm{loc}}(\mathbb R^d).
\]

\end{lemma}

\begin{proof}
For each $k>0$, define the truncation
\[
T_k(h) :=\max\{-k,\min\{h,k\}\}.
\]
Then $\abs{T_k(h)}\leq k$, and dominated convergence gives
\[
\nabla T_k(h) \longrightarrow \nabla h
\quad \text{in }L^2(\mathbb R^d),
\qquad
T_k(h)\longrightarrow h
\quad \text{in }H^1_{\mathrm{loc}}(\mathbb R^d).
\]
Fix $k$ and let $R > 1$.
For $d=2$, consider the logarithmic cutoff
\[
\eta_R(x) :=
\begin{cases}
1,& |x|\leq R,\\
\dfrac{\log(R^2/|x|)}{\log R},
& R < |x|<R^2,\\
0,& |x|\geq R^2.
\end{cases}
\]
Then
\[
\|T_k(h)\nabla\eta_R\|_{L^2(\mathbb R^2)}
\leq
k\left(\frac{2\pi}{\log R}\right)^{1/2}
\longrightarrow0
\quad\text{as } R\to\infty.
\]

For $d=3$, take $\eta\in C_c^\infty(B_2)$ equal to one on $B_1$ 
and set $\eta_R(x):=\eta(x/R)$.
By H\"older's inequality,
\[
  \begin{aligned}
\|T_k(h)\nabla\eta_R\|_{L^2(\mathbb R^3)}
&\leq 
\frac{C}{R}
\norm{T_k(h)}_{L^2(B_{2R}\setminus B_R)}\\
&\leq 
\frac{C}{R}|B_{2R}\setminus B_R|^{1/3}
\norm{T_k(h)}_{L^6(B_{2R}\setminus B_R)}\\
&\leq 
C\norm{h}_{L^6(B_{2R}\setminus B_R)}
\longrightarrow0
\quad\text{as } R\to\infty,
\end{aligned}
\]
since $|B_{2R}\setminus B_R|=R^3|B_2\setminus B_1|$ and $h \in L^6(\mathbb R^3)$.

In both cases, dominated convergence and the above estimates give
\[
  \begin{aligned}
    \|\nabla(\eta_R &  T_k(h)) -\nabla T_k(h)\|_{L^2(\mathbb R^d)}\\
\leq
&\|(1-\eta_R)\nabla T_k(h)\|_{L^2(\mathbb R^d)}
   +\|T_k(h)\nabla\eta_R\|_{L^2(\mathbb R^d)}
\longrightarrow0
\quad\text{as } R\to\infty.
\end{aligned}
\]
Choose $R_k\ge k$ such that
\[
\|\nabla(\eta_{R_k}T_k(h))-\nabla T_k(h)\|_{L^2(\mathbb R^d)}
<k^{-1}
\]
and set $h_k:=\eta_{R_k}T_k(h)$. 
Then $\nabla h_k\to\nabla h$ in $L^2(\mathbb R^d)$. 
Since $h_k=T_k(h)$ on $B_{R_k}$, we also have $h_k\to h$ in $H^1_{\mathrm{loc}}(\mathbb R^d)$.
\end{proof}

\begin{lemma}
  \label{lemma:characterization_grad_map}
  The gradient map
  \[
\nabla:\dot H^1(\mathbb R^d)\longrightarrow
\{
  F\in L^2(\mathbb R^d;\mathbb R^d)\,:\,
\operatorname{curl}F=0\text{ in }\mathcal D'(\mathbb R^d)\}
\]
is an isometric isomorphism. 
Here, $\operatorname{curl}F=0$ means that $\partial_iF_j=\partial_jF_i$ for all $1\le i,j\le d$.
\end{lemma}

\begin{proof}
By the completeness of $\dot H^1(\mathbb R^d)$ and \eqref{eqn:dotHone_isometric_norm},
the gradient is an isometry with closed range in $L^2(\mathbb R^d;\mathbb R^d)$. 
Clearly every gradient is curl-free.

Conversely, let $F\in L^2(\mathbb R^d;\mathbb R^d)$ with $\operatorname{curl}F=0$.
We may write
\[
F=\nabla u+H,
\]
where 
$u\in\dot H^1(\mathbb R^d)$ and $H$ is orthogonal to $\nabla(\dot H^1(\mathbb R^d))$.
In particular,
\[
\int_{\mathbb R^d}H\cdot\nabla\zeta\,dx=0,
\qquad \zeta\in C_c^\infty(\mathbb R^d),
\]
so that $\operatorname{div}H=0$ in $\mathcal D'(\mathbb R^d)$. 
We have 
\[
\Delta H_i
=\sum_{j=1}^d\partial_j^2 H_i
=\sum_{j=1}^d\partial_j\partial_i H_j
=\partial_i\operatorname{div}H
=0\quad\text{in }\mathcal D'(\mathbb R^d),
\]
since $H$ is curl-free and distributional derivatives commute.
By Weyl's lemma~\cite[Lemma~2]{Weyl1940}, each component of $H$ is an entire harmonic $L^2$ function and hence vanishes by the mean value property. 
Thus $F=\nabla u$.
\end{proof}

\section{Geometry, localization, and layer potentials}
\label{sec:geometry_and_localization}

We localize the Lipschitz theory introduced in Section~\ref{subsec:layer-potential_on_Lipschitz} to the regular part of the boundary. 
The capacity assumption on the singular set allows us to approximate zero-trace potentials by functions supported away from the boundary. 

\subsection{Geometry and assumptions}
\label{subsec:geometry_and_assumptions}
Throughout the remainder of the paper, 
$\Omega\subset\mathbb{R}^d$, $d=2,3$, is a bounded domain with connected boundary $\bdOmega$. 

A point $p\in\bdOmega$ is regular if $\Omega$ is locally Lipschitz at $p$.
More precisely, there exist an open neighborhood $U\subset\mathbb{R}^d$ of $p$, 
a rigid motion $R$, real numbers $a,b>0$, and a Lipschitz function 
\[
g : (-a,a)^{d-1} \to (-b,b),\qquad g(0)=0,
\]
such that
\[
    R(p)=0,\qquad R(U)=(-a,a)^{d-1}\times(-b,b),
\]
and, in $R(U)$, the boundary $R(\partial\Omega)$ is represented by
the graph $x_d=g(x')$, 
\[
  R(\bdOmega) \cap R(U)=\{ (x',g(x'))~|~x' \in (-a,a)^{d-1} \}
\]
and one of the two alternatives holds
\[
R(\Omega)\cap R(U)
=
\{(x',x_d)\in R(U):x_d<g(x')\},
\]
or
\[
R(\Omega)\cap R(U)
=
\{(x',x_d)\in R(U):x_d>g(x')\}.
\]
Any such open neighborhood $U$ will be called a regular graph neighborhood of $p$.

We denote the set of regular boundary points by $\bdOmegareg$ and define the singular part by
\[
    \bdOmegasing
    :=
    \bdOmega \setminus\bdOmegareg.
\]
By definition, $\bdOmegareg$ is relatively open in $\bdOmega$, and hence $\bdOmegasing$ is relatively closed. The singular set may contain non-Lipschitz singularities such as cusp points.

Throughout, $\mu$ denotes Lebesgue measure on $\mathbb R^d$
and $\sigma$ is the $(d-1)$-dimensional Hausdorff measure restricted to the surface under consideration.
By local Lipschitz regularity, $\sigma(K) < \infty$ for every $K \Subset \bdOmegareg$.
Here, we denote $A\Subset B$ if $A$ is compactly contained in $B$.

For $\varphi\in L^2(\bdOmega)$ supported in such a set $K$, 
we define $\SingleLayerOn{\Omega}[\varphi]$ by the same integral formula as in Section~\ref{subsec:layer-potential_on_Lipschitz}.

We assume that the singular part has zero Sobolev capacity,
\[
    \operatorname{Cap}_{1,2}
    \bigl((\partial\Omega)_{\mathrm{sing}}\bigr)=0,
\]
where, for any compact set $E\subset\mathbb{R}^d$,
    \[
        \operatorname{Cap}_{1,2}(E)
        :=
        \inf\left\{
        \|\zeta\|_{W^{1,2}(\mathbb{R}^d)}^2
        \,\middle|\,
        \zeta\in C_c^\infty(\mathbb{R}^d),\
        \zeta\ge1 \text{ in a neighborhood of }E
        \right\}.
    \]

Since $\mu(E)\leq\operatorname{Cap}_{1,2}(E)$ 
and the regular part is covered by countably many Lipschitz graphs,
we obtain
\begin{equation}\label{eqn:boundary_measure_zero}
\mu(\bdOmega)=0.
\end{equation}
We have the following cutoff property.
For every bounded open neighborhood $N$ of
$\bdOmegasing$ and every $\delta>0$, there exists $\eta\in C_c^\infty(N)$ such that
\begin{equation}\label{eqn:singular_cutoff}
0\leq\eta\leq1,\qquad
\eta=1 \text{ in a neighborhood of }
\bdOmegasing,\qquad
\|\eta\|_{H^1(\mathbb R^d)}<\delta.
\end{equation}
To see this,
fix $\chi\in C_c^\infty(N)$ equal to one near $\bdOmegasing$,
with $0\leq\chi\leq1$. Take $T\in C^\infty(\mathbb R)$ with
bounded derivative, $0\leq T\leq1$, $T=0$ on $(-\infty,0]$
and $T=1$ on $[1,\infty)$. For an admissible $\zeta$, the cutoff
$\eta=\chi T(\zeta)$ satisfies
$\|\eta\|_{H^1}\leq C_{\chi,T}\|\zeta\|_{H^1}$, which gives \eqref{eqn:singular_cutoff}.

\subsection{Geometric localization on the regular boundary}
\label{subsec:geometic_localization_on_reg_boundary}
To apply the classical theory of layer potentials locally,
we construct auxiliary bounded Lipschitz domains that agree with $\Omega$ near regular boundary points.

\begin{lemma}\label{lemma:partition_of_unity}
Let $K$ be a compact subset of $\bdOmegareg$. 
Then there exist finitely many regular graph neighborhoods $U_1,\dots,U_N \subset \mathbb{R}^d$, an open neighborhood $W_K \subset \mathbb{R}^d$ of $K$, and cutoff functions
\[
\rho_j\in C_c^\infty(\mathbb R^d),\qquad
0\le\rho_j\le1,\qquad
\operatorname{supp}\rho_j\Subset U_j
\quad (j=1,\dots,N),
\]
such that
\[
K \subset W_K \subset \bigcup_{j=1}^N U_j,
\qquad
\sum_{j=1}^N \rho_j = 1 \quad \text{on } W_K.
\]
\end{lemma}

\begin{proof}
For each $x\in K$, choose a regular graph neighborhood
$U_x$ and open sets
\[
  x\in 
  U_{x}^{\textrm{in}} \Subset 
  U_{x}^{\textrm{mid}} \Subset 
  U_x.
\]
By compactness of $K$, finitely many open sets $\{ U_{x_j}^{\textrm{in}} \}_{j=1}^N$ cover $K$. Denote $U_{x_j}^{\bullet}$ by $U_j^{\bullet}$ for brevity.
Choose $h_j\in C_c^\infty(\mathbb R^d)$, $0\le h_j\le1$, with
\[
h_j=1 \ \text{in a neighborhood of }\overline{U_j^{\mathrm{in}}},
\qquad
\operatorname{supp} h_j\Subset U_j^{\mathrm{mid}}.
\]
Define 
\[
  U^{\textrm{in}}:=\bigcup_{j=1}^N U_{j}^{\textrm{in}},
\qquad
H := \sum_{j=1}^N h_j.
\]
Then $H \geq 1$ on $U^{\textrm{in}}$. Choose an open neighborhood $W_K$ such that
\[
  K\subset W_K\Subset U^{\textrm{in}},
\]
and $\rho\in C_c^\infty(U^{\textrm{in}})$ satisfying $0\le\rho\le 1$ and $\rho=1$ on $W_K$.
Define
\[
\rho_j(x):=
\begin{cases}
\displaystyle
\rho(x)\frac{h_j(x)}{H(x)},
& x\in U^{\mathrm{in}},\\
0,
& x\in\mathbb R^d\setminus U^{\mathrm{in}}.
\end{cases}
\]
Since $H\ge1$ on $U^{\mathrm{in}}$ and
$\operatorname{supp}\rho\Subset U^{\mathrm{in}}$, the functions
$\rho_j$ are smooth on $\mathbb R^d$, satisfy
$\operatorname{supp}\rho_j\Subset U_j$ and $0\le \rho_j\le1$, and form
a partition of unity on $W_K$.
\end{proof}

\begin{lemma}\label{lemma:auxiliary_Lipschitz_domain}
  Let $U$ be a regular graph neighborhood and let $F \Subset \bdOmega \cap U$. Then there exist a bounded Lipschitz domain $D \subset \mathbb{R}^d$ and an open set $W \subset \mathbb{R}^d$ such that
\[
F\subset W\Subset U, \qquad
\partial D\cap W=\partial\Omega\cap W, \qquad
D\cap W=\Omega\cap W.
\]
Moreover, for every $\psi\in L^2(\bdOmega)$ with $\operatorname{supp}\psi\subset F$,
the extension $\widetilde\psi$ of
$\psi|_{\partial\Omega\cap W}$ by zero to $\partial D$
satisfies
\[
    \|\widetilde\psi\|_{L^2(\partial D)}
    =\|\psi\|_{L^2(\partial\Omega)},\qquad
    \mathcal S_{\partial D}[\widetilde\psi]
    =\mathcal S_{\partial\Omega}[\psi].
\]

\end{lemma}

\begin{proof}
Since $U$ is a regular graph neighborhood, there exist a rigid motion
$R$, numbers $a,b>0$, and a Lipschitz function $g$ such that
\[
  R(U)=(-a,a)^{d-1}\times(-b,b),
\qquad
R(\partial\Omega)\cap R(U)
=
\{(x',g(x'))~|~x'\in(-a,a)^{d-1}\}.
\]
Without loss of generality, we may assume that
\[
R(\Omega)\cap R(U)
=
\{(x',x_d)\in R(U):x_d<g(x')\}.
\]
Choose $M>b+1$ and set
\[
\widetilde{D}:=
\{
(x',x_d)\in\mathbb R^d
~|~
x'\in(-a,a)^{d-1},\,
-M<x_d<g(x')
\}.
\]
Then $\widetilde D$ is a bounded Lipschitz domain whose graph portion coincides with the graph $x_d=g(x')$, and
$\widetilde D\cap R(U)=R(\Omega)\cap R(U)$.
Choose an open set
$\widetilde{W}$ such that
\[
  R(F)\subset \widetilde{W}\Subset R(U).
\]
The geometric assertions follow by taking
\[
  D=R^{-1}(\widetilde{D}),
\qquad
W=R^{-1}(\widetilde{W}).
\]
The last identities follow directly from
$\support\psi\subset F \subset W$ and
$\partial D\cap W=\bdOmega\cap W$.
\end{proof}

\begin{lemma}\label{lemma:local_trace_estimate}
Let $K$ be a compact subset of $\bdOmegareg$. Then there exist a bounded
open set $U_K\subset\mathbb R^d$ with $K\subset U_K$ and a constant
$C_K>0$ such that
\[
\|\operatorname{Tr}_{\bdOmega} h\|_{L^2(K)}
\le
C_K
\|h\|_{H^1(U_K)}
\]
for every $h \in H^1(U_K)$.
Here the trace is defined locally using the auxiliary Lipschitz domains
provided by Lemma~\ref{lemma:auxiliary_Lipschitz_domain}; the resulting local traces are compatible on overlaps.
\end{lemma}
\begin{proof}
Choose finitely many regular graph neighborhoods
$U_1,\ldots,U_N$ covering $K$, and open sets $V_j$ such that
\[
K\subset\bigcup_{j=1}^N V_j,
\qquad
\overline{V_j}\Subset U_j.
\]
Set
\[
F_j:=K\cap\overline{V_j}.
\]
Then $K=\bigcup_{j=1}^N F_j$ and
$F_j\Subset\bdOmega\cap U_j$.
By Lemma~\ref{lemma:auxiliary_Lipschitz_domain}, for each $j$ there exist a bounded Lipschitz domain
$D_j$ and an open set $W_j$ such that
\[
F_j\subset W_j\Subset U_j,
\qquad
\partial D_j\cap W_j=\partial\Omega\cap W_j,
\qquad
D_j\cap W_j=\Omega\cap W_j.
\]
Choose a bounded open set $U_K$ containing
$\bigcup_{j=1}^N \overline{D_j}$.
The local traces induced by the domains $D_j$ are compatible on overlaps. Thus they define a trace $\operatorname{Tr}_{\bdOmega}h$ on $K$.
Since
\[
F_j\subset \partial\Omega\cap W_j
=
\partial D_j\cap W_j,
\]
the trace theorem on $D_j$ gives, for $h\in H^1(U_K)$,
\[
\|\operatorname{Tr}_{\partial\Omega}h\|_{L^2(F_j)}
=
\|\operatorname{Tr}_{\partial D_j}h\|_{L^2(F_j)}
\le
\|\operatorname{Tr}_{\partial D_j}h\|_{L^2(\partial D_j)}
\le
C_j\|h\|_{H^1(D_j)}
\le
C_j\|h\|_{H^1(U_K)}.
\]
Therefore,
\[
  \|\operatorname{Tr}_{\partial\Omega}h\|_{L^2(K)}^2
\le
\sum_{j=1}^N
\|\operatorname{Tr}_{\partial\Omega}h\|_{L^2(F_j)}^2
\le
\left(\sum_{j=1}^N C_j^2\right)
\|h\|_{H^1(U_K)}^2,
\]
which proves the claim.
\end{proof}

\begin{lemma}
  \label{lemma:compact-zero-trace}
Let $h\in H^1(\mathbb R^d)\cap L^\infty(\mathbb R^d)$ satisfy
\[
\operatorname{Tr} h=0
\qquad \textrm{a.e. on }\bdOmegareg.
\]
Then
\[
h\in
\overline{C_c^\infty(\mathbb R^d\setminus\bdOmega)}
^{\,H^1(\mathbb R^d)}.
\]
\end{lemma}

\begin{proof}
It suffices to prove the assertion for compactly supported $h$.
Indeed, choose $\chi\in C_c^\infty(\mathbb R^d)$ with
$0\le\chi\le1$ and $\chi=1$ on $B_1$, 
and set $h_R(x):=\chi(x/R)h(x)$, 
so that $h_R$ has compact support, retains the zero trace on
$\bdOmegareg$, and converges to $h$ in $H^1(\mathbb R^d)$.
Once the compactly supported case is proved, we may choose
$z_R\in C_c^\infty(\mathbb R^d\setminus\bdOmega)$
such that $\|z_R-h_R\|_{H^1}<R^{-1}$, giving
\[
\|z_R-h\|_{H^1}
\le R^{-1}+\|h_R-h\|_{H^1}\longrightarrow0.
\]

We therefore assume that $h$ has compact support.
By \eqref{eqn:singular_cutoff}, choose
$\eta_j\in C_c^\infty(\mathbb R^d)$ such that
\[
0\leq\eta_j\leq1,\qquad
\eta_j=1\ \text{in a neighborhood of } \bdOmegasing, \qquad
\|\eta_j\|_{H^1}\longrightarrow0.
\]
Passing to a subsequence, we may assume that
$\eta_j\to0$ a.e.

Let $h_j=(1-\eta_j)h$. We have
\[
\norm{h_j-h}_{H^1}
\leq\norm{h}_{L^\infty} \norm{\eta_j}_{L^2}
+ 
\|\eta_j\nabla h\|_{L^2}
+\|h\|_{L^\infty}\|\nabla\eta_j\|_{L^2}
\longrightarrow0,
\]
where the second term vanishes by the dominated convergence theorem.

Since $h_j=(1-\eta_j)h$, its trace vanishes a.e. on $\bdOmegareg$.
Moreover, $\operatorname{supp}h_j$ is compact and disjoint
from $\bdOmegasing$, so
\[
K_j:=\operatorname{supp}h_j\cap\bdOmega \Subset \bdOmegareg.
\]
Apply Lemma~\ref{lemma:partition_of_unity} to $K_j$, and denote the resulting
cutoffs by $\rho_1,\ldots,\rho_N$, subordinate to
regular graph neighborhoods $U_1,\ldots,U_N$.
Write
\[
h_j=\sum_{\ell=1}^N \rho_\ell h_j+r_j,
\qquad
r_j:=\left(1-\sum_{\ell=1}^N\rho_\ell\right)h_j.
\]
It suffices to approximate each $\rho_\ell h_j$ and $r_j$
in $H^1(\mathbb R^d)$ by functions in
$C_c^\infty(\mathbb R^d\setminus\bdOmega)$.
Since $\sum_{\ell=1}^N\rho_\ell=1$ near $K_j$,
$r_j$ has compact support disjoint from $\bdOmega$
and can be approximated directly by mollification.

Fix $\ell$ and set $u:=\rho_\ell h_j$.
In the coordinates of graph neighborhood $U_\ell$ with a graph function $g_\ell$, write
\[
\Gamma_\ell:=\bdOmega\cap U_\ell
=\{x\in U_\ell:x_d=g_\ell(x')\},
\qquad
U_\ell^+:=\{x\in U_\ell:x_d>g_\ell(x')\}.
\]
Then $u$ has compact support in $U_\ell$ and zero trace
on $\Gamma_\ell$. Define
\[
u_+(x):=
\begin{cases}
u(x), & x\in U_\ell^+,\\
0, & \text{otherwise}.
\end{cases}
\]
For every $\phi\in C_c^\infty(\mathbb R^d)$ and $1\le i\le d$,
integration by parts on $U_\ell^+$, using the zero trace of $u$
on $\Gamma_\ell$ and its compact support in $U_\ell$, gives
\[
\int_{\mathbb R^d}u_+\partial_i\phi\,dx
=
-\int_{U_\ell^+}(\partial_i u)\phi\,dx.
\]
Thus $u_+\in H^1(\mathbb R^d)$ with
$\nabla u_+=\mathbf1_{U_\ell^+}\nabla u$.

For $\varepsilon > 0$, translate $u_+$ in the positive $x_d$ direction by setting
\[
u_{+,\varepsilon}(x',x_d) :=u_+(x',x_d-\varepsilon).
\]
Then $u_{+,\varepsilon}\to u_+$ in $H^1(\mathbb R^d)$
as $\varepsilon\to0$.
For sufficiently small $\varepsilon>0$,
$\operatorname{supp}u_{+,\varepsilon}\Subset U_\ell^+$,
so mollification gives
$z_{+,\varepsilon}\in C_c^\infty(\mathbb R^d\setminus\bdOmega)$ converging to $u_+$ in $H^1(\mathbb R^d)$.

The same argument applies to $u_-:=u-u_+$,
using $U_\ell^-:=\{x\in U_\ell:x_d<g_\ell(x')\}$ and translating in the negative $x_d$ direction.
Adding the two approximations shows that $\rho_\ell h_j=u_++u_-$
can be approximated in $H^1(\mathbb R^d)$ by functions in $C_c^\infty(\mathbb R^d\setminus\bdOmega)$.
\end{proof}

\begin{lemma}\label{lemma:zero-trace-energy}
Let $h\in H^1_{\mathrm{loc}}(\mathbb R^d)$ satisfy
\[
\nabla h\in L^2(\mathbb R^d;\mathbb R^d),
\qquad
\operatorname{Tr} h=0 \quad\textrm{a.e. on } \bdOmegareg.
\]
If $d=3$, assume additionally that $h\in L^6(\mathbb R^3)$.
Then there exist
$z_k\in C_c^\infty(\mathbb R^d\setminus\bdOmega)$
such that
\[
\nabla z_k\longrightarrow\nabla h \quad\textrm{in }L^2(\mathbb R^d).
\]
\end{lemma}
\begin{proof}
By Lemma~\ref{lemma:compactly_supported_approximation}, 
there exist bounded,
compactly supported functions $h_k\in H^1(\mathbb R^d)$ such that
\[
    \nabla h_k \longrightarrow \nabla h
  \quad\text{in } L^2(\mathbb R^d).
\]
By construction, each $h_k$ has zero trace on $\bdOmegareg$.
Thus, by Lemma~\ref{lemma:compact-zero-trace}, 
we may choose
$z_k\in C_c^\infty(\mathbb R^d\setminus\bdOmega)$ such that
\[
\|\nabla z_k-\nabla h_k\|_{L^2}<k^{-1}.
\]
Consequently, $\nabla z_k\to\nabla h$ in $L^2(\mathbb R^d)$.
\end{proof}

\subsection{Local properties of single-layer potentials}
We use the localization results of Section~\ref{subsec:geometic_localization_on_reg_boundary} 
to study single-layer potentials with $L^2$ densities compactly supported in $\bdOmegareg$.

\begin{proposition}\label{prop:local_H1_estimate}
  Let $K \Subset \bdOmegareg$. For every $R>0$, there exists a constant $C_{K, R}<\infty$ such that, for every $\varphi \in L^2(\bdOmega)$ with $\support \varphi \subset K$,
  \[
    \SingleLayerOn{\Omega}[\varphi] \in H^1(B_R), \qquad
    \|\SingleLayerOn{\Omega}[\varphi]\|_{H^1(B_R)} \leq C_{K,R}\|\varphi\|_{L^2(\bdOmega)},
  \]
where $B_R:=B(0,R)$. In particular,
$\SingleLayerOn{\Omega}[\varphi] \in H^1_{\mathrm{loc}}(\mathbb R^d)$.
\end{proposition}

\begin{proof}
Fix $\varphi\in L^2(\partial\Omega)$ with
$\operatorname{supp}\varphi\subset K$.
Let $U_1,\ldots,U_N$, $W_K$, 
and $\rho_1,\ldots,\rho_N$ be as in Lemma~\ref{lemma:partition_of_unity}, 
and define
\[
\varphi_j:=(\rho_j|_{\bdOmega})\varphi .
\]
Since $\sum_{j=1}^N\rho_j=1$ on $W_K$,
\[
\varphi=\sum_{j=1}^N\varphi_j .
\]
Since
\[
\operatorname{supp}\varphi_j
\subset
\bdOmega\cap\operatorname{supp}\rho_j
\Subset
\bdOmega\cap U_j,
\]
applying Lemma~\ref{lemma:auxiliary_Lipschitz_domain} with $F=\bdOmega\cap \support \rho_j $ and $\psi=\varphi_j$ yields an auxiliary bounded Lipschitz domain $D_j$ and a density $\widetilde\varphi_j\in L^2(\partial D_j)$ such that
\[
\|\widetilde\varphi_j\|_{L^2(\partial D_j)}
=
\|\varphi_j\|_{L^2(\bdOmega)},
\qquad
\SingleLayerOn{D_j}[\widetilde\varphi_j]
=
\SingleLayerOn{\Omega}[\varphi_j].
\]
Hence,
\[
\SingleLayerOn{\Omega}[\varphi]
=
\sum_{j=1}^N \SingleLayerOn{\Omega}[\varphi_j]
=
\sum_{j=1}^N \SingleLayerOn{D_j}[\widetilde{\varphi}_j].
\]
Applying~\eqref{eqn:bounded_lipschitz_estimate} to each $D_j$ and using $0\leq\rho_j\leq1$,
we obtain, for every $R>0$,
\[
\|\SingleLayerOn{\Omega}[\varphi]\|_{H^1(B_R)}
\leq
\sum_{j=1}^N C_{D_j,R}\|\varphi_j\|_{L^2(\bdOmega)}
\leq
C_{K,R}\|\varphi\|_{L^2(\bdOmega)}.
\]
\end{proof}

\begin{lemma}
  \label{lemma:local_potential_decompositon}
Let $\varphi\in L^2(\bdOmega)$ with 
$\support\varphi \Subset \bdOmegareg$ and
$q\in(\partial\Omega)_{\mathrm{reg}}$.
Then there exist a regular graph neighborhood $U_q$ of $q$,
an open set $V_q\subset\mathbb R^d$, a cutoff
$\eta_q\in C_c^\infty(\mathbb R^d)$, a bounded Lipschitz domain
$D_q\subset\mathbb R^d$, and a density
$\widetilde\varphi_q\in L^2(\partial D_q)$ such that
\[
q\in V_q\Subset U_q,
\quad
\partial D_q\cap V_q=\bdOmega\cap V_q,
\qquad
D_q\cap V_q=\Omega\cap V_q,
\]
and
\[
0\le\eta_q\le1,
\quad
\eta_q=1 \text{ in a neighborhood of }\overline{V_q},
\quad
\operatorname{supp}\eta_q\Subset U_q.
\]
Moreover,
\[
\widetilde\varphi_q=\varphi
\quad\text{on }\partial D_q\cap V_q,
\]
and
\begin{equation}\label{eq:local-potential-decomposition}
  \SingleLayerOn{\Omega}[\varphi]
=
\SingleLayerOn{D_q}[\widetilde\varphi_q] + h_q
\qquad\text{in }V_q,
\end{equation}
where
\[
h_q
:=
\SingleLayerOn{\Omega}
\bigl[((1-\eta_q)|_{\partial\Omega})\varphi\bigr]
\]
is harmonic and $C^\infty$ in $V_q$.
\end{lemma}
\begin{proof}
Choose a regular graph neighborhood $U_q$ of $q$ and
$\eta_q\in C_c^\infty(\mathbb R^d)$ such that
\[
0\le \eta_q\le1,\qquad
\eta_q=1 \text{ in a neighborhood of }q,\qquad
\support\eta_q\Subset U_q.
\]
Applying Lemma~\ref{lemma:auxiliary_Lipschitz_domain} with
$F=\partial\Omega\cap\support\eta_q$ and
$\psi=(\eta_q|_{\partial\Omega})\varphi$ 
yields a bounded Lipschitz domain $D_q$, an open set $W_q$, and
$\widetilde\varphi_q\in L^2(\partial D_q)$ such that
\[
\SingleLayerOn{D_q}[\widetilde\varphi_q]
=
\SingleLayerOn{\Omega}
[(\eta_q|_{\bdOmega})\varphi].
\]
Choose $V_q$ such that
$ q\in V_q\Subset W_q $
and $\eta_q=1$ on a neighborhood of $\overline{V_q}$.
By linearity,
\[
  \SingleLayerOn{\Omega}[\varphi]
=
\SingleLayerOn{D_q}[\widetilde\varphi_q]
+
\SingleLayerOn{\Omega}[((1-\eta_q)|_{\partial\Omega})\varphi].
\]
Since
\[
\operatorname{dist}\!\left(
\overline{V_q}, 
\support\bigl(((1-\eta_q)|_{\partial\Omega})\varphi\bigr)
\right)>0,
\]
the second term is harmonic, and hence smooth, in $V_q$.
\end{proof}

\begin{lemma}
  \label{lemma:singe_layer_and_distributional_source}
Let $\varphi \in L^2(\bdOmega)$ with  
$\support\varphi \Subset \bdOmegareg.$
Then
\[
    \SingleLayerOn{\Omega}[\varphi]
    \in \Honeloc{\mathbb{R}^d},
\]
and
\[
    \Delta \SingleLayerOn{\Omega}[\varphi]
    =
    \varphi\,\delta_{\partial\Omega}
    \qquad
    \text{in } \mathcal{D}'(\mathbb{R}^d),
\]
where the distribution $\varphi\,\delta_{\partial\Omega}$ is defined by
\[
    \langle \varphi\,\delta_{\partial\Omega},\zeta\rangle
    :=
    \int_{\partial\Omega}\varphi\,\zeta\,d\sigma,
    \qquad
    \zeta \in C_c^\infty(\mathbb{R}^d).
\]
\end{lemma}

\begin{proof}
  The first assertion follows immediately from Proposition~\ref{prop:local_H1_estimate}.
Let $ K := \support\varphi.$
Since $K \Subset \bdOmegareg$, the set $K$ is compact and 
$\sigma(K)<\infty$, and hence
$
    \varphi \in L^1(K).
$
Let $\zeta \in C_c^\infty(\mathbb{R}^d)$. Since
$\Gamma$ is locally integrable and both
$K$ and $\support \zeta$ are compact, we have
\[
    \sup_{y\in K}
    \int_{\support\zeta} |\Gamma(x-y)|\,dx
    < \infty.
\]
Thus, by Fubini's theorem, 
\begin{align*}
    \left\langle
        \Delta \SingleLayerOn{\Omega}[\varphi],
        \zeta
    \right\rangle
    &=
    \int_K \varphi(y)
    \int_{\mathbb{R}^d}
        \Gamma(x-y)(\Delta\zeta(x))
    \,dx\,d\sigma(y)
    \\
    &=
    \int_K \varphi(y)\zeta(y)\,d\sigma(y),
\end{align*}
where in the last equality we used
$\Delta\Gamma = \delta_0.$
This proves the last identity.
\end{proof}

\subsection{Density core and finite-energy estimates}
We now introduce the density core and establish the finiteness 
of the Dirichlet energy of the associated single-layer potentials.

Set
\[
\mathcal D_2(\bdOmega)
:=
\left\{
\varphi\in L^2(\bdOmega):
\support\varphi\Subset\bdOmegareg
\right\},
\]
and denote its zero-charge subspace by
\[
\mathcal D_{2,0}(\bdOmega)
:=
\left\{
\varphi\in\mathcal D_2:
\int_{\bdOmega}\varphi\,d\sigma=0
\right\}.
\]
\begin{definition}
  \label{def:density_core}
The density core is defined by
\[
\DEcirc(\bdOmega)
:=
\begin{cases}
\mathcal D_{2,0}(\bdOmega), & d=2,\\
\mathcal D_2(\bdOmega),     & d=3.
\end{cases}
\]
\end{definition}
In dimension two, the zero-charge condition is imposed to suppress the
nondecaying logarithmic far-field term, whereas no such condition is
needed in dimension three.

When no confusion can arise, the dependence on $\bdOmega$ will be suppressed from the notation for the spaces introduced below. 

\begin{lemma}
  \label{lemma:core_potential_far_field_estimate}
Let $\varphi\in\DEcirc$ satisfy
$\support\varphi\subset B_{R_0}$ for some $R_0>0$.
Then, for $|x|\ge 2R_0$,
\[
\left|\SingleLayerOn{\Omega}[\varphi](x)\right|
\le
\frac{C_{R_0}}{|x|}
\|\varphi\|_{L^1(\bdOmega)},
\]
and
\[
\left|\nabla \SingleLayerOn{\Omega}[\varphi](x)\right|
\le
\frac{C_{R_0}}{|x|^2}
\|\varphi\|_{L^1(\bdOmega)}.
\]
\end{lemma}
\begin{proof}
Let $K:=\support\varphi\subset B_{R_0}$. For $d=2$, 
\[
    \mathcal{S}_{\bdOmega}[\varphi](x)
    =
    \int_K
    \bigl(\Gamma(x-y)-\Gamma(x)\bigr)
    \varphi(y)\,d\sigma(y),
\]
since $\int_K \varphi\,d\sigma=0$.
For $y\in K$ and $0\le t\le1$, the condition $|x|\ge2R_0$ gives
$
    |x-ty| \ge |x|-|y| \ge \frac{|x|}{2}.
$
Since
\[
    |\nabla\Gamma(z)|\le C|z|^{1-d},
\]
the mean value theorem yields
\[
    |\Gamma(x-y)-\Gamma(x)|
    \le C\frac{|y|}{|x|^{d-1}}.
\]
The first inequality follows by integrating over $K$.
The second inequality follows by the same argument, using $ |\nabla^2 \Gamma(z)| \le C|z|^{-d}$.

For $d=3$, no cancellation is needed. Indeed, for $y\in K$,
\[
|\Gamma(x-y)|\le C|x|^{-1},
\qquad
|\nabla\Gamma(x-y)|\le C|x|^{-2},
\]
since $|x-y|\ge |x|/2$, and the conclusion follows.
\end{proof}

\begin{corollary}\label{cor:form_core_global_finite_enargy}
  Let $K\Subset \bdOmegareg $. Then there exists $C_K$ such that, for every 
  $\varphi\in\DEcirc$ with $\support \varphi\subset K$, 
\[
    \|\nabla \SingleLayerOn{\Omega}[\varphi]\|_{L^2(\mathbb R^d)}
    \le
    C_K\|\varphi\|_{L^2(\bdOmega)}.
\]
In particular,
for every $\varphi\in\mathcal D_E^\circ$,
\[
\SingleLayerOn{\Omega}[\varphi]\in\dot H^1(\mathbb R^d).
\]
When $d=3$, $\SingleLayerOn{\Omega}[\varphi]$ is the unique 
$L^6(\mathbb R^3)$ representative of its class.
\end{corollary}

\begin{proof}
Choose $R_0>0$ such that $K\subset B_{R_0}$.
By Proposition~\ref{prop:local_H1_estimate},
\[
\|\nabla \SingleLayerOn{\Omega}[\varphi]\|_{L^2(B_{2R_0})}
\leq C_K\|\varphi\|_{L^2(\bdOmega)}.
\]
On the other hand, Lemma~\ref{lemma:core_potential_far_field_estimate} gives
\[
\begin{aligned}
\|\nabla \SingleLayerOn{\Omega}[\varphi]\|
_{L^2(\mathbb R^d\setminus B_{2R_0})}
&\leq C_{R_0}\|\varphi\|_{L^1(\bdOmega)}
\left(\int_{2R_0}^{\infty}r^{d-5}\,dr\right)^{1/2}\\
&\leq C_K\|\varphi\|_{L^2(\bdOmega)},
\end{aligned}
\]
where we used $d=2,3$ and $\sigma(K)<\infty$. 
Combining these estimates proves the desired inequality.
By Proposition~\ref{prop:local_H1_estimate},
\[
\SingleLayerOn{\Omega}[\varphi]\in\dot H^1(\mathbb R^d).
\]
Finally, when $d=3$, 
Section~\ref{subsec:homogeneous-sobolev} gives
$\SingleLayerOn{\Omega}[\varphi] - c\in L^6(\mathbb R^3)$
for some $c\in\mathbb R$.
Since $\SingleLayerOn{\Omega}[\varphi]$ vanishes at infinity by Lemma~\ref{lemma:core_potential_far_field_estimate} we have $c=0$.

\end{proof}

\subsection{Jump relations and Green's identities}
We establish the jump relations on the regular boundary and derive Green's identities using cutoffs near the singular set.

\begin{lemma}
  \label{lemma:energy-trace}
Let $\varphi\in\DEcirc$ and $h\in H^1_{\mathrm{loc}}(\mathbb R^d)$ satisfy $\nabla h\in L^2(\mathbb R^d;\mathbb R^d)$.
When $d=3$, assume additionally that $h\in L^6(\mathbb R^3)$.
Then
\[
\int_{\mathbb R^d}
\nabla h\cdot\nabla\SingleLayerOn{\Omega}[\varphi]\,dx
=
-\int_{\bdOmega}\varphi\,\operatorname{Tr}h\,d\sigma.
\]
\end{lemma}

\begin{proof}
By Lemma~\ref{lemma:compactly_supported_approximation} and mollification, 
we may choose $h_k\in C_c^\infty(\mathbb R^d)$ such that
\[
    \nabla h_k\longrightarrow\nabla h
    \quad\text{in }L^2(\mathbb R^d),
    \qquad
    h_k\longrightarrow h
    \quad\text{in }H^1_{\mathrm{loc}}(\mathbb R^d).
\]
By Lemma~\ref{lemma:singe_layer_and_distributional_source},
\[
\int_{\mathbb R^d}
\nabla h_k \cdot\nabla\SingleLayerOn{\Omega}[\varphi]\,dx
=
-\int_{\bdOmega}\varphi\,\operatorname{Tr} h_k \,d\sigma.
\]

Let $K\Subset \bdOmegareg$ be a compact set with $\operatorname{supp} \varphi\subset K$.
By Corollary~\ref{cor:form_core_global_finite_enargy},
\[
    \left|\int_{\mathbb R^d}
    \nabla(h_k - h)\cdot\nabla \SingleLayerOn{\Omega}[\varphi]\,dx\right|
    \leq
    C_K
    \norm{\varphi}_{L^2(\bdOmega)}
    \norm{\nabla(h_k - h)}_{L^2(\mathbb R^d)}
    \longrightarrow 0.
\]
By Lemma~\ref{lemma:local_trace_estimate},
\[
    \left|\int_{\bdOmega}
    \varphi\,\operatorname{Tr}(h_k - h)\,d\sigma\right|
    \leq
    C_K
    \norm{\varphi}_{L^2(\bdOmega)}
    \norm{h_k - h}_{H^1(U_K)}
    \longrightarrow 0,
\]
where $U_K$ is a bounded open set in $\mathbb R^d$ containing $K$.
Passing to the limit proves the identity.
\end{proof}

\begin{proposition}
  \label{prop:core-jump}
Let $\varphi\in\DEcirc$. Then the following jump relations hold: 
\[
\SingleLayerOn{\Omega}[\varphi]\big|^+ (x)
=
\SingleLayerOn{\Omega}[\varphi]\big|^- (x),
\]
and
\[
  \frac{\partial}{\partial \nu}
  \SingleLayerOn{\Omega}[\varphi] \bigg|^\pm(x)
=
\pm\frac12\varphi(x)
+
\operatorname{p.v.}\!
\int_{\bdOmega}
\partial_{\nu_x}\Gamma(x-y)\varphi(y)\,d\sigma(y)
\]
for a.e. $x \in \bdOmegareg$.
The traces and the principal-value expression belong to
$L^2_{\mathrm{loc}}((\bdOmega)_{\mathrm{reg}})$.
\end{proposition}

\begin{proof}
Fix $q\in(\bdOmega)_{\mathrm{reg}}$ and choose
$D_q$, $V_q$, $\eta_q$, and $\widetilde\varphi_q$
as in the proof of Lemma~\ref{lemma:local_potential_decompositon}.
Applying the jump relations for Lipschitz domains to \eqref{eq:local-potential-decomposition}, 
and using the smoothness of $h_q$, 
gives the first identity and
\[
  \frac{\partial}{\partial\nu}
\SingleLayerOn{\Omega}[\varphi]\bigg|^\pm
=
\pm\frac12\varphi
+
K_{\partial D_q}^*\widetilde\varphi_q
+
\nu\cdot\nabla h_q
\quad\text{a.e. on }
\bdOmega\cap V_q.
\]

Since $\varphi\in L^1(\bdOmega)$ and
$\eta_q=1$ in a neighborhood of $\overline{V_q}$,
the integral defining $\nu_x\cdot\nabla h_q(x)$
is absolutely convergent.
Consequently,
\[
\begin{aligned}
\KstarOn{D_q}\widetilde\varphi_q(x)
+\nu_x\cdot\nabla h_q(x)
&=
\operatorname{p.v.}\!
\int_{\bdOmega}
\partial_{\nu_x}\Gamma(x-y)
\eta_q(y)\varphi(y)\,d\sigma(y)\\
&\quad+
\int_{\bdOmega}
\partial_{\nu_x}\Gamma(x-y)
(1-\eta_q(y))\varphi(y)\,d\sigma(y)\\
&=
\operatorname{p.v.}\!
\int_{\bdOmega}
\partial_{\nu_x}\Gamma(x-y)\varphi(y)\,d\sigma(y).
\end{aligned}
\]

The smoothness of $h_q$ and the Lipschitz estimates give local $L^2$ regularity of the traces and the principal-value expression.
Since $\bdOmegareg$ is a countable union of compact sets, the cover
$\{V_q\}_{q\in(\bdOmega)_{\mathrm{reg}}}$
admits a countable subcover.
Therefore, the identities hold a.e. on
$\bdOmegareg$.
\end{proof}

We have the following form of Green's identities.
\begin{proposition}\label{prop:core-green}
Let $\varphi,\psi\in\DEcirc$ and set
\[
u:=\SingleLayerOn{\Omega}[\varphi],
\qquad
v:=\SingleLayerOn{\Omega}[\psi].
\]
Let $N\subset\mathbb{R}^d$ be a bounded open neighborhood of
$\bdOmegasing$ such that
\[
\overline N\cap
(\support\varphi\cup\support\psi)=\varnothing.
\]
Then for every $\varepsilon>0$, there exists
$\zeta\in C_c^\infty(N)$ satisfying
\[
0\leq\zeta\leq1,\qquad
\zeta=1 \quad\text{in a neighborhood of }
(\bdOmega)_{\mathrm{sing}},\qquad
\|\zeta\|_{H^1(\mathbb R^d)}<\varepsilon,
\]
such that
\[
\begin{aligned}
&\left|
\int_\Omega\nabla u\cdot\nabla v\,dx
-\int_{(\bdOmega)_{\mathrm{reg}}}
(1-\zeta)v\,\partial_\nu u|^-\,d\sigma
\right|\\
&\quad=
\left|
\int_{\mathbb R^d\setminus\overline\Omega}
\nabla u\cdot\nabla v\,dx
+\int_{(\bdOmega)_{\mathrm{reg}}}
(1-\zeta)v\,\partial_\nu u|^+\,d\sigma
\right|
<\varepsilon.
\end{aligned}
\]

\end{proposition}

\begin{proof}
 Fix $\varepsilon > 0$.
The potentials $u$ and $v$ are smooth in a neighborhood of $\overline N$, 
since $\overline N$ is disjoint from $\support\varphi\cup\support\psi$.
Hence
\[
C_{u,v,N}
:=
\|\nabla u\cdot\nabla v\|_{L^2(N)}
+
\|v\nabla u\|_{L^2(N)}
<\infty.
\]
By \eqref{eqn:singular_cutoff},
we may choose $\zeta\in C_c^\infty(N)$ such that
\[
0\leq\zeta\leq1,
\quad
\zeta=1 \quad\text{in a neighborhood of } \bdOmegasing,
\quad
\|\zeta\|_{H^1(\mathbb R^d)}
<
\frac{\varepsilon}{1 + C_{u,v,N}}.
\]
By Proposition~\ref{prop:core-jump} and the Cauchy--Schwarz inequality,
\[
\int_{\bdOmegareg}
\left|(1-\zeta)v\,\partial_\nu u|^\pm\right|\,d\sigma
\leq
\|v\|_{L^2(K_\zeta,d\sigma)}
\|\partial_\nu u|^\pm\|_{L^2(K_\zeta,d\sigma)}
<\infty,
\]
where
$
K_\zeta
:= \support \bigl((1-\zeta)|_{\bdOmega}\bigr)
\Subset \bdOmegareg.
$

Let $w=(1-\zeta)v$ and $K=\support w\cap \overline{\Omega}$.
Since $\Omega$ is bounded and $w$ vanishes in a neighborhood of $\bdOmegasing$, $K$ is compact and $K\cap\bdOmega\Subset \bdOmegareg$. 
By compactness and Lemma~\ref{lemma:local_potential_decompositon}, 
choose finitely many open sets $V_1,\ldots,V_m$ covering $K\cap\bdOmega$
and bounded Lipschitz domains $D_1,\ldots,D_m$ such that
\[
\partial D_j\cap V_j=\bdOmega\cap V_j,
\quad
D_j\cap V_j=\Omega\cap V_j,
\quad
u=\SingleLayerOn{D_j}[\widetilde\varphi_j]+h_j
    \qquad\text{in }V_j,
\]
where $\widetilde\varphi_j\in L^2(\partial D_j)$ and $h_j$ is smooth and harmonic in $V_j$.

Let $V_0\Subset\Omega$ be an open set containing $K\setminus\bigcup_{j=1}^{m}V_j$.
Choose $\rho_j\in C_c^\infty(V_j)$, $0\leq j\leq m$, 
such that $\sum_{j=0}^{m}\rho_j=1$ in a neighborhood of $K$.

For $1\leq j\leq m$, 
set $u_j:=\mathcal S_{\partial D_j}[\widetilde\varphi_j]$.
Since $\operatorname{supp}(\rho_jw)\Subset V_j$ and $D_j\cap V_j=\Omega\cap V_j$, 
integration by parts gives
\[
\begin{aligned}
    \int_{\Omega\cap V_j}
    \nabla u\cdot\nabla(\rho_jw)\,dx
    &=\int_{D_j}\nabla u_j\cdot\nabla(\rho_jw)\,dx
    +\int_{D_j\cap V_j}\nabla h_j\cdot\nabla(\rho_jw)\,dx\\
    &=\int_{\partial\Omega\cap V_j}
    \rho_jw\bigl(\partial_\nu u_j|^-+\partial_\nu h_j\bigr)
    \,d\sigma\\
    &=\int_{\partial\Omega\cap V_j}
    \rho_jw\,\partial_\nu u|^-\,d\sigma.
\end{aligned}
\]

Since $\rho_0w\in H_0^1(\Omega)$ and $u$ is harmonic
in $\Omega$, we have
$\int_\Omega\nabla u\cdot\nabla(\rho_0w)\,dx=0$.
Summing the identities and using
$\sum_{j=0}^{m}\rho_jw=w$ in $\Omega$, we obtain
\[
\begin{aligned}
  \int_{\bdOmegareg}
(1-\zeta)v\,\partial_\nu u|^-\,d\sigma
&=
\int_\Omega
\nabla u\cdot\nabla((1-\zeta)v)\,dx\\
&=
\int_\Omega(1-\zeta)\nabla u\cdot\nabla v\,dx
-
\int_\Omega v \nabla u\cdot\nabla\zeta\,dx.
\end{aligned}
\]
Consequently,
\[
  \begin{aligned}
  \left|
\int_\Omega\nabla u\cdot\nabla v\,dx
-
\int_{\bdOmegareg}
(1-\zeta)  
 v\,\partial_\nu u|^-\,d\sigma 
\right|
&=
\left|
\int_\Omega\zeta\nabla u\cdot\nabla v\,dx
+
\int_\Omega v \nabla u\cdot\nabla\zeta\,dx
\right| \\
&\leq C_{u,v,N}\|\zeta\|_{H^1}
<\varepsilon.
\end{aligned}
\]

Finally, by \eqref{eqn:boundary_measure_zero}, Lemma~\ref{lemma:energy-trace} and Proposition~\ref{prop:core-jump},
\[
    \int_{\mathbb R^d}\nabla u\cdot\nabla v\,dx
    +\int_{\bdOmegareg}
    (1-\zeta) v
    \bigl(\partial_\nu u|^+-\partial_\nu u|^-\bigr)\,d\sigma
    =-\int_{\partial\Omega}\zeta\varphi v\,d\sigma=0,
\]
since $\zeta$ vanishes on $\operatorname{supp}\varphi$.
This proves the equality and completes the proof.
\end{proof}

\section{The energy space and the Neumann–Poincar\'e operator}
\label{sec:energy_space_and_np_operator}
We construct the energy space of boundary densities 
and define the Neumann–Poincar\'e operator in terms of the interior and exterior Dirichlet energies.

\subsection{The density space}
For $\varphi, \psi \in \DEcirc$, set
  \[
    e(\varphi,\psi):= 
    \int_{\mathbb{R}^d}
    \nabla \SingleLayerOn{\Omega}[\varphi]\cdot 
    \nabla \SingleLayerOn{\Omega}[\psi]\,dx.
  \]

By Corollary~\ref{cor:form_core_global_finite_enargy} this is a well-defined symmetric bilinear form.
If $e(\varphi,\varphi)=0$, then $\SingleLayerOn{\Omega}[\varphi]$ is constant,
which implies $\varphi=0$ by Lemma~\ref{lemma:singe_layer_and_distributional_source}.
Thus $e$ is an inner product on $\DEcirc$. 
We denote the induced norm on $\DEcirc$ by
\[
    \|\varphi\|_E
    :=
    e(\varphi,\varphi)^{1/2},
    \qquad
    \varphi\in\DEcirc.
\]
We define the single-layer density space as the completion of $\DEcirc$ with respect to this norm,
\[
    \DE(\bdOmega)
    :=
    \overline{\DEcirc}^{\,\|\cdot\|_E}.
\]
The inner product $e$ extends uniquely to $\DE$, 
and we denote its extension by $\langle\cdot,\cdot\rangle_E$.

Each element $\Phi\in\DE$ is represented by a $\norm{\cdot}_E$-Cauchy sequence $\{\varphi_k\}$ in $\DEcirc$.
We use the same notation for an equivalence class and its representative whenever no confusion arises.

If $\Phi,\Psi\in\DE$ are represented by $\{\varphi_k\}$ and $\{\psi_k\}$ in
$\DEcirc$, respectively, then
\[
\langle\Phi,\Psi\rangle_E
=
\lim_{k\to\infty}e(\varphi_k,\psi_k).
\]
We continue to denote this extension by $e$; thus
\[
e(\Phi,\Psi)=\langle\Phi,\Psi\rangle_E,
\qquad
\Phi,\Psi\in\DE.
\]

\begin{remark}
By Corollary~\ref{cor:form_core_global_finite_enargy}, 
for every $K\Subset\bdOmegareg$ there exists $C_K>0$ such that
\[
    \|\varphi\|_E
    \leq C_K\|\varphi\|_{L^2(\bdOmega)}
\]
whenever $\varphi\in\DEcirc$ and $\support\varphi\subset K$.
The completion defining $\mathcal D_E$, however, 
imposes no common compact support on its approximating sequences.
Their supports may approach the singular set, 
and the corresponding constants $C_K$ need not remain uniformly bounded.
More generally, a bound of the form
\[
    |F(\varphi)|
    \le C_{\support\varphi}\|\varphi\|_E
\]
does not guarantee that $F$ extends continuously to $\DE$.
Such an extension requires a bound independent of $\support \varphi$.
\end{remark}

\subsection{The potential and field spaces}

By Corollary~\ref{cor:form_core_global_finite_enargy}, 
$\SingleLayerOn{\Omega}$ maps $\mathcal D_E^\circ$ into $\dot H^1(\mathbb R^d)$. 
We define the potential space by 
\[
\PE(\bdOmega)
:=
\overline{
\left\{
\SingleLayerOn{\Omega}[\varphi]
\,:\,
\varphi\in\DEcirc
\right\}
}^{\,\dot H^1(\mathbb{R}^d)}.
\]
By \eqref{eqn:dotHone_isometric_norm} and the definition of the energy norm, 
\[
\norm{\SingleLayerOn{\Omega}[\varphi]}_{\dot H^1}
=
\norm{\varphi}_E,
\qquad \varphi \in \DEcirc.
\]
Since its range is dense in $\PE$,
$\SingleLayerOn{\Omega}$ extends uniquely to an isometric isomorphism
\[
  \SingleLayerOn{\Omega}:
    \DE
    \longrightarrow
    \PE.
\]
We use the same notation for this extension.

The associated field space is defined by
\[
    \FE(\bdOmega)
    :=
    \nabla\PE(\bdOmega)
    =
    \overline{\left\{
        \nabla \SingleLayerOn{\Omega}[\varphi]~|~\varphi \in\DEcirc
      \right\}
  }^{\,L^2(\mathbb R^d;\mathbb R^d)},
\]
where the last equality follows from \eqref{eqn:dotHone_isometric_norm}.
We thus obtain the isometric isomorphisms
\[
\DE
\xrightarrow{\;\SingleLayerOn{\Omega}\;}
\PE
\xrightarrow{\;\nabla\;}
\FE.
\]

Each density in $\DE$ also induces a distributional source supported on $\bdOmega$.
\begin{lemma}
  \label{lemma:distributional_source}
For $\Phi\in\DE$, define
$\Lambda_\Phi\in\mathcal D'(\mathbb R^d)$ by
\[
\langle\Lambda_\Phi,\zeta\rangle
:=
\int_{\mathbb R^d}
\nabla\SingleLayerOn{\Omega}[\Phi]\cdot\nabla\zeta\,dx,
\qquad \zeta\in C_c^\infty(\mathbb R^d).
\]
Then
\[
  \Lambda_\Phi=-\Delta\SingleLayerOn{\Omega}[\Phi],
\qquad
\operatorname{supp}\Lambda_\Phi\subset\bdOmega.
\]
In particular, $\SingleLayerOn{\Omega}[\Phi]$ is harmonic
in $\mathbb R^d\setminus\bdOmega$.
\end{lemma}

\begin{proof}
Let $u$ be any representative of $\SingleLayerOn{\Omega}[\Phi]$. 
By definition,
\[
\langle\Lambda_\Phi,\zeta\rangle
=\int_{\mathbb R^d}\nabla u\cdot\nabla\zeta\,dx
=\langle-\Delta u,\zeta\rangle,
\]
which is independent of the choice of representative.

For $\varphi\in\DEcirc$, Lemma~\ref{lemma:singe_layer_and_distributional_source} gives
\[
    \Lambda_{\varphi}
    =-\varphi\,\delta_{\bdOmega}.
\]
Let $\{\varphi_k\}\subset\DEcirc$ represent $\Phi$. 
Since $\SingleLayerOn{\Omega}[\varphi_k]\to u$ in $\dot H^1(\mathbb R^d)$,
\[
\langle\Lambda_{\varphi_k}-\Lambda_\Phi,\zeta\rangle
=
\int_{\mathbb R^d}
\nabla(\SingleLayerOn{\Omega}[\varphi_k] - u)
\cdot\nabla\zeta\,dx
\longrightarrow0
\]
for every $\zeta\in C_c^\infty(\mathbb R^d)$.
Since each $\Lambda_{\varphi_k}$ is supported on the closed set $\bdOmega$, 
so is $\Lambda_\Phi$.
Therefore, $u$ is harmonic in $\mathbb R^d\setminus\bdOmega$ by Weyl's lemma.
\end{proof}

\subsection{Intrinsic characterization of the potential and field spaces}
By Lemma~\ref{lemma:distributional_source}, each $u\in\PE$ is harmonic in $\mathbb R^d\setminus\bdOmega$. 
We now establish the converse.

Recall from Lemma~\ref{lemma:characterization_grad_map}, 
\[
\mathcal G
:=\nabla\dot H^1(\mathbb R^d)
=\{F\in L^2(\mathbb R^d;\mathbb R^d):
\operatorname{curl}F=0\text{ in }\mathcal D'(\mathbb R^d)\}.
\]
For any open set $D\subseteq\mathbb R^d$, define
\[
\begin{aligned}
\mathcal H(\partial D)
&:=\{u\in\dot H^1(\mathbb R^d):
\Delta u=0\text{ in }\mathcal D'(\mathbb R^d\setminus\partial D)\},\\[4pt]
\mathcal Z(\partial D)
&:=\overline{\{\nabla\varphi:
\varphi\in C_c^\infty(\mathbb R^d\setminus\partial D)\}}^{L^2(\mathbb R^d;\mathbb R^d)}.
\end{aligned}
\]
By the definition of the distributional divergence,
\[
\begin{aligned}
\nabla\mathcal H(\partial D)
&=\{F\in\mathcal G:
\operatorname{div}F=0
\text{ in }\mathcal D'(\mathbb R^d\setminus\partial D)\}\\
&=\mathcal G\cap\mathcal Z(\partial D)^\perp.
\end{aligned}
\]
Since $\mathcal Z(\partial D)$ is a closed subspace of $\mathcal G$, 
we have the orthogonal decomposition
\begin{equation}\label{eqn:field_decomposition}
\mathcal G=\nabla\mathcal H(\partial D)\oplus\mathcal Z(\partial D).
\end{equation}

This decomposition is closely related to Weyl's orthogonal decomposition of irrotational fields \cite[Theorem II]{Weyl1940}.
In our setting, 
the stronger requirement that the fields be curl-free in all of $\mathbb R^d$ 
arises naturally from the fact that single-layer potentials belong to $\dot H^1(\mathbb R^d)$.

\begin{theorem}[Intrinsic characterization]
\label{thm:intrinsic_space_characterization}
We have
\[
  \PE(\bdOmega)=\mathcal H(\bdOmega),
  \qquad
  \mathcal F_E(\bdOmega)=\nabla\mathcal H(\bdOmega).
\]
\end{theorem}

\begin{proof}
For the characterization of $\PE$, one inclusion follows from Lemma~\ref{lemma:distributional_source}.
To see the converse, 
let $u \in \dot H^1(\mathbb R^d)$ satisfy 
\[
  \Delta u =0
  \quad\text{in }
  \mathcal D'(\mathbb R^d\setminus \bdOmega).
\]
Since $\PE$ is a closed subspace of $\dot H^1(\mathbb R^d)$,
we may write
\[
u = v+w,
\qquad
v\in\PE,
\qquad
w\in\PE^\perp.
\]
Since $v$ is harmonic off $\bdOmega$, so is $w$.
It remains to show that $w=0$ in $\dot H^1(\mathbb R^d)$.

By orthogonality and Lemma~\ref{lemma:energy-trace},
\[
0=\int_{\mathbb R^d}
\nabla w\cdot\nabla\SingleLayerOn{\Omega}[\psi]\,dx
=-\int_{\bdOmega}\psi\operatorname{Tr}w\,d\sigma,
\qquad \psi\in\DEcirc.
\]
For $d=3$, take the $L^6$ representative of $w$. 
Since $\DEcirc=\mathcal D_2$,
the above identity implies that $\operatorname{Tr}w=0$ a.e. on $\bdOmegareg$.

For $d=2$, choose $\rho\in\mathcal D_2$ with
$\int_{\bdOmega}\rho\,d\sigma=1$, and set
\[
c:=\int_{\bdOmega}\rho\operatorname{Tr}w\,d\sigma.
\]
Applying the above identity to
$\psi-(\int_{\bdOmega}\psi\,d\sigma)\rho\in\DEcirc$ gives
\[
\int_{\bdOmega}\psi(\operatorname{Tr}w-c)\,d\sigma=0,
\qquad \psi\in\mathcal D_2.
\]
Replacing $w$ by $w-c$, we obtain a representative with zero trace on $\bdOmegareg$.

In both dimensions, Lemma~\ref{lemma:zero-trace-energy} yields
$z_n\in C_c^\infty(\mathbb R^d\setminus\bdOmega)$
such that 
\[
  \nabla z_n\rightarrow \nabla w
  \quad \text{in }L^2(\mathbb R^d).
\]
Since $w$ is harmonic off $\bdOmega$, 
\[
0=\int_{\mathbb R^d}\nabla w\cdot\nabla z_n\,dx
\longrightarrow \|\nabla w\|_{L^2(\mathbb R^d)}^2.
\]
Thus $w=0$ in $\dot H^1(\mathbb R^d)$ and hence $u\in\PE$. 
This proves
$\PE(\bdOmega)=\mathcal H(\bdOmega)$.
The second assertion follows by taking gradients on both sides.
\end{proof}

\subsection{Neumann--Poincar\'e operator and jump relations}
For $\Phi,\Psi\in \DE$,
define the interior and exterior energy forms by
\[
\begin{aligned}
e^{-}(\Phi,\Psi)
&:= \int_{\Omega}
    \nabla \SingleLayerOn{\Omega}[\Phi]\cdot 
    \nabla \SingleLayerOn{\Omega}[\Psi]
    \, dx,\\
e^{+}(\Phi,\Psi)
&:= \int_{\mathbb{R}^d\setminus\overline\Omega}
    \nabla \SingleLayerOn{\Omega}[\Phi]\cdot 
    \nabla \SingleLayerOn{\Omega}[\Psi]
    \, dx.
\end{aligned}
\]
By \eqref{eqn:boundary_measure_zero} and the isometry of $\nabla \SingleLayerOn{\Omega}$,
we have
\begin{equation}
  \label{eqn:e_decomposition}
    e(\Phi,\Psi)=e^-(\Phi,\Psi)+e^+(\Phi,\Psi),
    \qquad \Phi,\Psi\in\mathcal D_E.
\end{equation}
Moreover, the Cauchy–Schwarz inequality gives
\[
|e^\pm(\Phi,\Psi)|
\leq \|\Phi\|_E \|\Psi\|_E,
\qquad\Phi,\Psi\in\DE.
\]
Thus $e^\pm$ are bounded symmetric bilinear forms on $\mathcal D_E$.

\begin{definition}[Neumann--Poincar\'e operator on $\DE$]
We define the Neumann--Poincar\'e operator on $\DE$ to be the unique bounded linear operator
$K_{\bdOmega}^* : \DE \longrightarrow \DE$
satisfying
\begin{equation}
  \label{eqn:NP-operator_energy_def}
  \bigl\langle K_{\bdOmega}^* [\Phi], \Psi\bigr\rangle_E
=
\frac{1}{2}
\bigl(
e^{+}(\Phi,\Psi) - e^{-}(\Phi,\Psi)
\bigr),
\qquad
\Phi,\Psi\in\DE.
\end{equation}
Existence and uniqueness follow from the Riesz representation theorem.
\end{definition}

Propositions~\ref{prop:core-jump} and~\ref{prop:core-green} relate the forms $e^\pm$ on $\DEcirc$ to the normal traces through boundary integrals with cutoffs.
For $\Phi\in\DE$, we define the corresponding normal traces
$\partial_\nu^\pm \SingleLayerOn{\Omega}[\Phi]\in\DE$ by
\begin{equation}
  \label{eqn:energy-norm-trace}
  \langle\partial_\nu^\pm \SingleLayerOn{\Omega}[\Phi],\Psi\rangle_E
=\pm e^\pm(\Phi,\Psi),
\qquad \Psi\in\DE.
\end{equation}

\begin{corollary}
  \label{cor:self-adjointness_and_jump_relations_in_the_energy_space}
The operator $\KstarOn{\Omega}$ on $\DE$ is self-adjoint and satisfies
\[
\bigl\|\KstarOn{\Omega}\bigr\|\le\frac12.
\]
Moreover, for every $\Phi\in\DE$,
\[
  \partial_\nu^\pm \SingleLayerOn{\Omega}[\Phi]
=
\left(\pm\frac12 I+\mathcal K_{\bdOmega}^*\right)\Phi \qquad \text{in }\DE.
\]

\end{corollary}

\begin{proof}
The symmetry of $e^{\pm}$ implies that $\KstarOn{\Omega}$ is self-adjoint. 
For every $\Phi\in\DE$,
\[
\left|
\bigl\langle \KstarOn{\Omega} \Phi,\Phi\bigr\rangle_E
\right|
\le \frac{1}{2} \left(
e^{+}(\Phi,\Phi)
+
e^{-}(\Phi,\Phi)
\right)
= \frac{1}{2}\|\Phi\|_E^2.
\]
The norm bound follows from self-adjointness.
Combining \eqref{eqn:e_decomposition}-\eqref{eqn:energy-norm-trace} gives the jump relations.
\end{proof}

\subsection{Identification with the classical Lipschitz theory}
We show that, on bounded Lipschitz domains, 
the single-layer potential and the Neumann–Poincar\'e operator agree with their classical counterparts.

\begin{proposition}
  \label{prop:identify_classical_theory}
Suppose that $(\bdOmega)_{\mathrm{sing}}=\varnothing$.
Let
\[
\mathcal H_{\mathrm{cl}}(\bdOmega)
:=
\begin{cases}
H^{-1/2}_0(\bdOmega), & d=2,\\
H^{-1/2}(\bdOmega), & d=3.
\end{cases}
\]
Then the identity on $\DEcirc$ extends to a canonical isomorphism
\[
\DE(\bdOmega)
\cong \mathcal H_{\mathrm{cl}}(\bdOmega).
\]
Under this identification, 
$\SingleLayerOn{\Omega}$ and $\KstarOn{\Omega}$ agree with their classical counterparts on $\mathcal H_{\mathrm{cl}}(\bdOmega)$,
with single-layer potentials understood modulo constants.
\end{proposition}

\begin{proof}
We suppress the boundary subscript 
and write $\mathcal S_{\mathrm{cl}}$ and $\mathcal K^*_\mathrm{cl}$ for the classical operators
and $\mathcal S_E$ and $\mathcal K_E^*$ for their counterparts constructed above.

Since $\bdOmegasing = \varnothing$,  
$\Omega$ is a bounded Lipschitz domain, and we have
\[
\DEcirc
=
\begin{cases}
L^2_0(\bdOmega), & d=2,\\
L^2(\bdOmega), & d=3.
\end{cases}
\]
By Lemma~\ref{lemma:energy-trace},
\begin{equation}
  \label{eqn:norm_and_classical_pairing}
\langle\varphi,\psi\rangle_E
=-\langle\varphi,\mathcal S_{\mathrm{cl}}[\psi]\rangle_{-1/2,1/2},
\qquad\varphi,\psi\in \DEcirc.
\end{equation}
Thus $\|\varphi\|_E=\|\varphi\|_q$ for every
$\varphi\in\mathcal D_E^\circ$.
By the norm equivalence in Section~\ref{subsec:layer-potential_on_Lipschitz},
the norms $\norm{\cdot}_E$ and $\norm{\cdot}_{H^{-1/2}(\bdOmega)}$ are equivalent on $\mathcal D_E^\circ$.

For $d=3$, the density of $\DEcirc$ in $\mathcal H_{\mathrm{cl}}$ is immediate,
since $L^2(\bdOmega)$ is dense in $H^{-1/2}(\bdOmega)$.
For $d=2$, let $\Phi\in H^{-1/2}_0(\bdOmega)$ and
choose $\varphi_k\in L^2(\bdOmega)$ converging to $\Phi$ in $H^{-1/2}(\bdOmega)$.
Since $\int_{\bdOmega}\varphi_k\,d\sigma\to0$, 
we may subtract the mean of each $\varphi_k$ without affecting the convergence. 
The norm equivalence now yields the claimed isomorphism.

To identify the single-layer potentials, 
let $\Phi\in\mathcal H_{\mathrm{cl}}$ and
choose $\varphi_k\in\DEcirc$ converging to $\Phi$ in both norms.
By \eqref{eqn:bounded_lipschitz_estimate},
\[
    \mathcal S_{\mathrm{cl}}[\varphi_k] 
    \longrightarrow 
    \mathcal S_{\mathrm{cl}}[\Phi]
    \quad \text{in }H^1_{\mathrm{loc}}(\mathbb R^d).
\]
On the other hand, since the two potentials agree on $\DEcirc$, the isometry of $\mathcal S_E$ gives
\[
  \nabla \mathcal S_{\mathrm{cl}}[\varphi_k]
  =\nabla \mathcal S_{E}[\varphi_k]
    \longrightarrow  
    \nabla \mathcal S_E[\Phi]
    \quad \text{in }L^2(\mathbb R^d).
\]
Since both convergences imply convergence of
$\nabla S_{\mathrm{cl}}[\varphi_k]$ in $L^2_{\mathrm{loc}}(\mathbb R^d)$,
\[
\nabla S_{\mathrm{cl}}[\Phi]
=\nabla S_E[\Phi]
\quad\text{a.e. in }\mathbb R^d.
\]
Thus the two potentials agree modulo constants.

Finally, let $\varphi,\psi\in\DEcirc$. The classical jump relations and Green's identities give
\[
  e^{\pm}(\varphi,\psi)
=
- \innerprod{
\left(\frac{1}{2} I \pm\mathcal K_{\mathrm{cl}}^*\right)\varphi}
{\mathcal S_{\mathrm{cl}}[\psi]}_{-1/2,1/2}.
\]
Since $\DEcirc$ is invariant under $\mathcal K_{\mathrm{cl}}^*$,
\eqref{eqn:NP-operator_energy_def} and \eqref{eqn:norm_and_classical_pairing} give
\[
\begin{aligned}
  \innerprod{\mathcal K_E^*[\varphi]}{\psi}_E
&=\frac12\bigl(e^+(\varphi,\psi) - e^-(\varphi,\psi)\bigr)\\
&=-\innerprod{\mathcal K_{\mathrm{cl}}^*[\varphi]}{
\mathcal S_{\mathrm{cl}}[\psi]}_{-1/2,1/2} \\ 
&=\innerprod{\mathcal K_{\mathrm{cl}}^*[\varphi]}{\psi}_E.
\end{aligned}
\]
The equality $\mathcal K_E^* = \mathcal K^*_{\mathrm{cl}}$ follows by density and continuity.
\end{proof}

\subsection{Field representation of the Neumann–Poincar\'e operator}
The field spaces for different domains are closed subspaces of the same Hilbert space
\[
\mathcal X:=L^2(\mathbb R^d;\mathbb R^d).
\]
This allows us to compare the corresponding NP operators under rescaling. 

Using the isometric isomorphism $\nabla \SingleLayerOn{\Omega}$, 
define
\begin{equation}\label{eqn:NP_fieldspace_def}
  A_{\Omega} :=
  (\nabla \SingleLayerOn{\Omega})
  \KstarOn{\Omega} (\nabla \SingleLayerOn{\Omega})^{-1} :
  \FE \to \FE.
\end{equation}
Then $A_{\Omega}$ is bounded and self-adjoint, with $\norm{A_{\Omega}} \le \frac{1}{2}$. 

For $F,H \in \FE$, 
the isometry of $\nabla \SingleLayerOn{\Omega}$ and \eqref{eqn:NP-operator_energy_def} give
\[
  \begin{aligned}
    \innerprod{A_\Omega F}{H}_{\mathcal X}
    &= \innerprod{\KstarOn{\Omega}   (\nabla \SingleLayerOn{\Omega})^{-1} F}{
     (\nabla \SingleLayerOn{\Omega})^{-1}H}_{E}  \\ 
    &=\frac{1}{2}\left(
    \int_{\mathbb{R}^d\setminus \overline{\Omega}} 
    F\cdot {H} \, dx
    - \int_{\Omega} F\cdot {H} \, dx
    \right).
  \end{aligned}
\]

For $s\in L^\infty(\mathbb R^d)$, 
define the multiplication operator 
\[
M_s:\mathcal X\longrightarrow\mathcal X,
\qquad
M_sF:=sF.
\]
For an open set $D\subseteq\mathbb R^d$, 
define its signed characteristic function by
\begin{equation}
  \label{eqn:signed_char_def}
  s_D:=\mathbf 1_{\mathbb R^d\setminus D}-\mathbf 1_D.
\end{equation}
Since $M_{s_\Omega}$ need not preserve $\FE$, 
we consider its compression to $\FE$.

\begin{proposition}\label{prop:field_compression}
Let $P:\mathcal X\to\FE$ be the orthogonal projection. 
The operator $A_{\Omega}$ satisfies 
\[
  A_\Omega F=\frac{1}{2} P M_{s_\Omega}F, \qquad F\in\FE.
\]
\end{proposition}

\begin{proof}
  For $F,H\in\FE$, the preceding calculation, \eqref{eqn:boundary_measure_zero}, and the orthogonality of $P$ give
\[
  \innerprod{A_\Omega F}{H}_{\mathcal X} 
  =\frac{1}{2}\innerprod{M_{s_{\Omega}}F}{H}_{\mathcal X}
  =\frac{1}{2}\innerprod{P M_{s_{\Omega}}F}{H}_{\mathcal X},
\]
where the last equality uses $H=PH$.
The assertion follows since both $A_\Omega F$ and $\frac12PM_{s_\Omega}F$ belong to $\FE$.
\end{proof}

In view of Theorem~\ref{thm:intrinsic_space_characterization} and Proposition~\ref{prop:field_compression}, 
we extend the notation \eqref{eqn:NP_fieldspace_def} to arbitrary open sets $D\subseteq\mathbb R^d$ by setting
\[
A_D:\nabla\mathcal H(\partial D)\longrightarrow\nabla\mathcal H(\partial D),
\qquad
A_DF:=\frac12P_DM_{s_D}F,
\]
where $P_D$ denotes the orthogonal projection of $\mathcal X$ onto $\nabla\mathcal H(\partial D)$.

\begin{remark}\label{remark:sign_char_remark}
  An alternative choice in \eqref{eqn:signed_char_def} is 
  \[
    \widetilde s_D:=\mathbf1_{\mathbb R^d\setminus\overline D}-\mathbf1_D=s_D-\mathbf1_{\partial D}.
  \]
Let $\widetilde{A}_D$ denote the corresponding compression. 
Then
\[
A_D=\widetilde A_D
\quad\Longleftrightarrow\quad
\mu(\partial D)=0.
\]
If $\mu(\partial D)=0$, then
\[
\|M_{s_D}-M_{\widetilde s_D}\|_{\mathcal L(\mathcal X)}
=\|\mathbf1_{\partial D}\|_{L^\infty(\mathbb R^d)}
=0.
\]
Hence $A_D=\widetilde A_D$.

Conversely, suppose that $\mu(\partial D)>0$. 
Choose a ball $B$ with $\mu(B\cap\partial D)>0$ and $u\in C_c^\infty(\mathbb R^d)$ such that $u(x)=x_1$ on $B$. 
Set $F:=P_D\nabla u$. 

By \eqref{eqn:field_decomposition}, $\nabla u-F\in\mathcal Z(\partial D)$, 
whose elements vanish Lebesgue almost everywhere on $\partial D$ by definition. 
Thus, by the orthogonality of $P_D$,
\[
\langle(A_D-\widetilde A_D)F,F\rangle_{\mathcal X}
=\frac12\int_{\partial D}|F|^2\,dx
\geq\frac12\mu(B\cap\partial D)>0.
\]

By \eqref{eqn:boundary_measure_zero},  
the representation of the NP operator on $\Omega$ is independent of this choice.
We adopt \eqref{eqn:signed_char_def} since $s_D=1-2\mathbf1_D$ ensures that almost everywhere convergence of characteristic functions implies 
strong convergence of the corresponding multiplication operators, 
a property used in the next section.
\end{remark}

\section{Blow-up limits and local spectral transfer}
\label{sec:local_spectral_transfer}
We show that each spectral point of the model operator at $p\in\bdOmega$ 
gives rise to a singular Weyl sequence for 
$\KstarOn{\Omega}$ whose field energy concentrates at $p$.

From now on, 
we work with the complexifications of the spaces and operators introduced in the preceding section, 
retaining the same notation. 
All inner products and the forms $e$ and $e^\pm$ are taken to be linear in the first argument and conjugate-linear in the second.

The density space $\mathcal D_E$ is now understood as the completion of the complex-valued density core $\mathcal D_E^\circ$. Scalar functions and potentials are complex-valued, while vector fields take values in $\mathbb C^d$. In particular, the ambient space becomes
\[
\mathcal X=L^2(\mathbb R^d;\mathbb C^d),
\qquad
\langle F,H\rangle_{\mathcal X}
=\int_{\mathbb R^d}F\cdot\overline H\,dx.
\]
The maps
\[
\mathcal S_{\bdOmega}:\mathcal D_E\longrightarrow\mathcal P_E,
\qquad
\nabla\mathcal S_{\bdOmega}:\mathcal D_E\longrightarrow\mathcal F_E
\]
are unitary, and $\KstarOn{\Omega}$ remains bounded and self-adjoint with
$\|\KstarOn{\Omega}\|\leq\tfrac12$.

\subsection{Rescaled fields and model operators}
Fix $p\in\bdOmega$. 
A sequence of rescaling triples at $p$ is a sequence satisfying
\[
(c_n,r_n,R_n)\in\mathbb R^d\times\mathbb R_{>0}\times SO(d),
\qquad c_n\to p,\qquad r_n\to0.
\]
Here, we allow the centers $c_n$ to move with $n$, 
so that the rescaling can accommodate local geometries such as cusps.
Under the change of coordinates $z=r_n^{-1}R_n(x - c_n)$,
the rescaled domains are given by
\begin{equation}\label{eqn:blow-up-Omega_n}
\Omega_n:=r_n^{-1}R_n(\Omega-c_n).
\end{equation}
The corresponding field transformation is described by the operator  
$U_n:\mathcal X\to\mathcal X$ given by
\begin{equation}\label{eqn:UnF_def}
(U_nF)(z):=r_n^{d/2}R_nF(c_n + r_nR_n^{-1}z).
\end{equation}
A change of variables gives
\[
\norm{U_n F}_{\mathcal X}^2 = \int_{\mathbb{R}^d} r_n^d 
\left| F(c_n + r_n R_n^{-1}z)  \right|^2 dz
= \norm{F}_{\mathcal X}^2,
\]
and since the transformation is invertible, $U_n$ is unitary on $\mathcal X$.
The transformation also maps gradient fields to gradient fields: if $F=\nabla u$, then by the chain rule and $(R_n^{-1})^T=R_n$,
\begin{equation}\label{eqn:Un_grad_formula}
  (U_n F)(z) = \nabla_z \left[ r_{n}^{d/2-1} u(c_n + r_n R_n^{-1} z) \right].
\end{equation}

The rescaled field space is 
\begin{equation}
\mathcal F_n :=U_n\FE \subset \mathcal X,
\end{equation}
which is closed since $U_n$ is unitary. 
Write $\mathcal Z=\mathcal Z(\bdOmega)$
and $\mathcal Z_n:=\mathcal Z(\bdOmega_n)$.
By \eqref{eqn:Un_grad_formula} and the analogous formula for $U_n^{-1}$,
together with the correspondence between $\bdOmega$
and $\bdOmega_n$ under rescaling, we have
\[
    U_n\mathcal G=\mathcal G,\qquad
    U_n\mathcal Z=\mathcal Z_n.
\]
Applying $U_n$ to the orthogonal decomposition~\eqref{eqn:field_decomposition}
therefore yields
\begin{equation}
  \label{eqn:field-decomposition-n}
    \mathcal G = \mathcal F_n \oplus \mathcal Z_n,
    \qquad
    \mathcal F_n = \mathcal G \cap \mathcal Z_n^\perp.
\end{equation}
In particular,
\[
\mathcal F_n=\nabla\mathcal H(\bdOmega_n),
\qquad
P_{\Omega_n}=U_nP_\Omega U_n^{-1}
:\mathcal X\longrightarrow\mathcal F_n.
\]
Since $s_\Omega(c_n+r_nR_n^{-1}z)=s_{\Omega_n}(z)$, we have
\[
M_{s_{\Omega_n}}=U_nM_{s_\Omega}U_n^{-1}
:\mathcal X\longrightarrow\mathcal X.
\]
Consequently,
\[
A_{\Omega_n}=U_nA_\Omega U_n^{-1}
:\mathcal F_n\longrightarrow\mathcal F_n.
\]
Each $A_{\Omega_n}$ is unitarily equivalent to $A_\Omega$, 
and hence is bounded and self-adjoint on $\mathcal F_n$, with $\norm{A_{\Omega_n}} = \norm{A_\Omega} \leq\frac12$.

We now introduce the notion of a blow-up model.

\begin{definition}[Blow-up model]\label{def:blow-up-model}
Fix $p\in \bdOmega$.
Let $\Omega_* \subset \mathbb R^d$ be an open set with $\mu(\bdOmega_*) = 0$ and let $\mathcal F_*$ be a closed subspace of $\mathcal X$.
We call $(\Omega_*, \mathcal F_*)$ a blow-up model of $\Omega$ at $p$ 
if there exists a sequence of rescaling triples at $p$ 
such that the associated rescaled domains $\Omega_n$ and field spaces $\mathcal F_n$ satisfy
\[
    \mathbf{1}_{\Omega_n} \longrightarrow \mathbf{1}_{\Omega_*}
    \quad\text{a.e. in } \mathbb R^d,
    \qquad
  P_{\Omega_n} \longrightarrow P_*
    \quad\text{strongly on } \mathcal X,
\]
where $P_*$ denotes the orthogonal projection onto $\mathcal F_*$.
The associated model operator
$A_*:\mathcal F_*\to\mathcal F_*$ is defined by
\[
  A_*:=\frac12 P_* M_{s_{\Omega_*}}\big|_{\mathcal F_*}.
\]
\end{definition}
Since $s_{\Omega_*}$ is real-valued with $\abs{s_{\Omega_*}}\leq 1$ 
and $P_*$  is an orthogonal projection, 
the model operator $A_*$ is self-adjoint with $\norm{A_*}\leq\tfrac12$.

\begin{example}[A slit in the blow-up limit]
  \label{example:slit_in_blowup_limit}
Let $r_n=2^{-n^2}$ and set
\[
Q=(-1,1)\times(0,1),\qquad
E_k=[r_{2k},r_{2k}+r_{2k}^2]\times[0,r_{2k}],
\quad k\geq1.
\]
Consider the domain
\[
\Omega=Q\setminus\bigcup_{k=1}^{\infty}E_k.
\]
The domain $\Omega$ is locally Lipschitz at every boundary
point except the origin, where every neighborhood contains
vertical boundary segments with opposite outward normals.

Let $p=0$ and consider the rescaled domains
\[
\Omega_n=r_n^{-1}\Omega.
\]
Observe that
\[
r_n^{-1}E_k
=
\frac{r_{2k}}{r_n}
\left(
[1, 1+r_{2k}]
\times
[0,1]
\right).
\]
As $n\to\infty$, 
the rectangles $r_n^{-1}E_k$ with $2k<n$ escape to infinity, 
while those with $2k>n$ shrink to the origin. 
Both assertions hold uniformly in $k$ since
\[
\frac{r_{2k}}{r_n}\geq\frac{r_{n-1}}{r_n}\longrightarrow\infty
\quad(2k<n),
\qquad
\frac{r_{2k}}{r_n}\leq\frac{r_{n+1}}{r_n}\longrightarrow0
\quad(2k>n).
\]

Set
\[
\mathbb H:=\mathbb R\times(0,\infty),
\qquad S:=\{1\}\times[0,1],
\]
and note that $r_n^{-1}Q$ exhausts $\mathbb H$. 

Choose a nonzero density $\eta\in C_c^\infty(S^\circ)$
with zero mean, where $S^\circ=\{1\}\times(0,1)$, and set
\[
F(x):=\nabla\int_S\Gamma(x-y)\eta(y)\,d\sigma(y).
\]
Choose $\varphi\in C_c^\infty(H)$ such that
$\varphi|_{S^{\circ}}=\eta$.

Along the even subsequence $n=2m$, the remaining rectangle
\[
r_{2m}^{-1}E_m=[1,1+r_{2m}]\times[0,1]
\]
collapses to the slit $S$ as $m\to\infty$.
Thus, for every compact set $K\subset \mathbb H\setminus S$,
we have $K\subset\Omega_{2m}$ for all sufficiently large
$m$, while $S\subset\bdOmega_{2m}$ for every $m$.
Hence
\[
\mathbf{1}_{\Omega_{2m}}\longrightarrow
\mathbf{1}_{\mathbb H\setminus S}
\qquad\text{pointwise in }\mathbb R^2.
\]

Extending $\eta$ by zero to $\bdOmega_{2m}$,
we have
\[
F=\nabla \mathcal S_{\bdOmega_{2m}}[\eta]
\in\mathcal F_{2m}
\]
for every $m$. 
By orthogonality and Lemma~\ref{lemma:energy-trace},
\[
\begin{aligned}
\|P_{\Omega_{2m}}\nabla\varphi\|_{\mathcal X}
&\geq
\frac{|\langle P_{\Omega_{2m}}\nabla\varphi,F
\rangle_{\mathcal X}|}{\|F\|_{\mathcal X}}
=\frac{|\langle\nabla\varphi,F\rangle_{\mathcal X}|}{\|F\|_{\mathcal X}}\\
&=\frac{\|\eta\|_{L^2(S)}^2}{\|F\|_{\mathcal X}}>0,
\end{aligned}
\]
where the right-hand side is independent of $m$.

Along the odd subsequence, every compact subset of
$\mathbb H$ is contained in $\Omega_{2m+1}$ for all
sufficiently large $m$. Hence
\[
    \mathbf 1_{\Omega_{2m+1}}
    \longrightarrow \mathbf 1_{\mathbb H}
    \quad\text{pointwise in }\mathbb R^2.
\]
Taking $K=\overline{\operatorname{supp}\varphi}$,
we see that $\operatorname{supp}\varphi$ is disjoint from $\bdOmega_{2m+1}$ for all sufficiently large $m$. Hence $\nabla\varphi\in\mathcal Z_{2m+1}$, and therefore
\[
  P_{\Omega_{2m+1}}\nabla\varphi=0.
\]
Since $\mu(S)=0$, the two pointwise limits agree almost everywhere, and hence
\[
\mathbf1_{\Omega_n}\longrightarrow\mathbf1_{\mathbb H}
\quad\text{a.e. in }\mathbb R^2.
\]
However, the sequence $P_{\Omega_n}\nabla\varphi$ fails to converge in $\mathcal X$. 
Thus the convergence of the field projections in Definition~\ref{def:blow-up-model} does not follow from that of the characteristic functions.

This example also shows that removing a set of Lebesgue measure zero may change the field space.
Indeed, since $F\in\mathcal G$ and
\[
    \operatorname{div}F=\eta\delta_S
    \quad\text{in }\mathcal D'(\mathbb R^2),
\]
we have
\[
    F\in\nabla\mathcal H(\partial(\mathbb H\setminus S)),
    \qquad
    F\notin\nabla\mathcal H(\partial\mathbb H).
\]

\end{example}

\subsection{Local spectral transfer}
We first isolate the consequences of the two convergence conditions in Definition~\ref{def:blow-up-model} for arbitrary sequences of open sets and closed subspaces. 
We then use inverse rescaling to obtain concentration at a prescribed boundary point.

\begin{proposition}
\label{prop:conv_compressed_output}
Let $D_n,D\subseteq\mathbb R^d$ be open sets. 
Let $\mathcal V_n, \mathcal V$ be closed subspaces of $\mathcal X$ with orthogonal projections $P_n,P$, respectively. 
Suppose that
\[
 \mathbf 1_{D_n}\longrightarrow\mathbf 1_D
 \quad\text{a.e. in }\mathbb R^d,
 \qquad
 P_n\longrightarrow P \quad\text{strongly on }\mathcal X.
\]
Set
\[
 A_n=\frac12 P_n M_{s_{D_n}}\big|_{\mathcal V_n},
 \qquad 
 A=\frac12 P M_{s_D}\big|_{\mathcal V}.
\]
Both $A_n$ and $A$ are self-adjoint on their respective spaces.
Then the following hold.
\begin{itemize}
\item[(i)] If $F_n\in\mathcal V_n$ and $F_n\to F$ strongly in $\mathcal X$,
then $F\in\mathcal V$ and, for every $\lambda\in\mathbb C$,
\[
 (A_n-\lambda I)F_n\longrightarrow (A-\lambda I)F
 \qquad\text{strongly in }\mathcal X.
\]
\item[(ii)] For every $\lambda\in\sigma(A)$,
\[
 \operatorname{dist}\bigl(\lambda,\sigma(A_n)\bigr)\longrightarrow0 .
\]
\end{itemize}
\end{proposition}

\begin{proof}
  By \eqref{eqn:signed_char_def} and assumption,
\[
  \abs{s_{D_n} - s_D} 
= 2\abs{\mathbf1_{D_n} - \mathbf1_D}
\longrightarrow 0
  \qquad\text{a.e. in }\mathbb R^d.
\]
As $|s_{D_n}|\leq 1$, dominated convergence gives 
$M_{s_{D_n}}\longrightarrow M_{s_D}$ strongly on $\mathcal X$. 
Since the projections and multiplication operators are contractions, 
\[
  F_n=P_nF_n\longrightarrow PF,
  \qquad
  P_nM_{s_{D_n}}F_n\longrightarrow PM_{s_D}F.
\]
Thus $F=PF\in\mathcal V$, and (i) follows.

For (ii), fix $\lambda\in\sigma(A)$ and let $\varepsilon>0$.
By Weyl's criterion, there exists $f\in\mathcal V$ such that
\[
  \|f\|_{\mathcal X}=1,
  \qquad
  \|(A-\lambda I)f\|_{\mathcal X}<\varepsilon.
\]
Setting $f_n:=P_nf$, we have $f_n\to f$.
Hence, the spectral theorem and (i) give
\[
  \limsup_{n\to\infty}\operatorname{dist}(\lambda,\sigma(A_n))
  \leq \lim_{n\to\infty}
  \frac{\|(A_n-\lambda I)f_n\|_{\mathcal X}}
       {\|f_n\|_{\mathcal X}}
  =\|(A-\lambda I)f\|_{\mathcal X}<\varepsilon.
\]
Letting $\varepsilon\to0$ proves (ii).
\end{proof}

The next lemma shows that inverse rescaling concentrates the $L^2$ energy of a strongly convergent sequence of fields near $p$.

\begin{lemma}\label{lemma:energy_concentration}
  Let $U_n$ be as in \eqref{eqn:UnF_def}, with $c_n\to p$ and $r_n\to0$.
Suppose that $F_n\to F$ strongly in $\mathcal X$.
Then for every $\delta>0$,
\[
  \lim_{n\rightarrow \infty}
\left\|
\mathbf{1}_{\mathbb R^d\setminus B(p,\delta)}U_n^{-1} F_n
\right\|_{\mathcal X}
=0.
\]
Consequently, $U_n^{-1}F_n\rightharpoonup0$ in $\mathcal X$.
\end{lemma}

\begin{proof}
Fix $\delta>0$. 
For all sufficiently large $n$, we have $|c_n-p|<\delta/2$. 
If $x=c_n+r_nR_n^{-1}z\in\mathbb R^d\setminus\overline{B(p,\delta)}$,
then
\[
  r_n|z|=|x-c_n|
  \geq |x-p|-|c_n-p|>\delta/2.
\]
By the unitarity of $U_n$ and a change of variables,
\[
\begin{aligned}
  \|\mathbf 1_{\mathbb R^d\setminus B(p,\delta)}
  U_n^{-1}F_n\|_{\mathcal X}
  &\leq \|F_n-F\|_{\mathcal X}
  +\|\mathbf 1_{\mathbb R^d\setminus B(p,\delta)}
  U_n^{-1}F\|_{\mathcal X}\\
  &\leq \|F_n-F\|_{\mathcal X}
  +\left(\int_{|z|>\delta/(2r_n)}
  |F(z)|^2\,dz\right)^{1/2}
  \longrightarrow 0.
\end{aligned}
\]

To prove weak convergence, let $H\in\mathcal X$.
Splitting the inner product over $B(p,\delta)$ and its complement, 
we obtain
\[
\begin{aligned}
  |\langle U_n^{-1}F_n,H\rangle_{\mathcal X}|
  \leq 
  \|F_n\|_{\mathcal X}\|H\|_{L^2(B(p,\delta))}
  +\|\mathbf 1_{\mathbb R^d\setminus B(p,\delta)}
  U_n^{-1}F_n\|_{\mathcal X}\|H\|_{\mathcal X}.
\end{aligned}
\]
Hence, we have
\[
  \limsup_{n\to\infty}
  |\langle U_n^{-1}F_n,H\rangle_{\mathcal X}|
  \leq \|F\|_{\mathcal X}\|H\|_{L^2(B(p,\delta))}.
\]
Letting $\delta \to 0$ completes the proof.
\end{proof}

Recall that, by the singular Weyl criterion~\cite[Section~6.4]{Teschl2009},  $\lambda\in\sigma_{\mathrm{ess}}(\KstarOn{\Omega})$ 
if and only if there exists a sequence $\{\Phi_k\}$ in $\DE$
such that
\[
    \|\Phi_k\|_E=1,\qquad
    \Phi_k\rightharpoonup0,\qquad
    \|(\KstarOn{\Omega}-\lambda I)\Phi_k\|_E
    \longrightarrow0.
\]

\begin{definition}[Local spectrum]
  \label{def:local_spectrum}
For $p\in\bdOmega$, 
we define $\sigma_{\mathrm{loc}}(\KstarOn{\Omega};p)$
to be the set of $\lambda\in\mathbb C$ 
for which there exists a sequence $\{\Phi_k\}$ in $\DE$ satisfying
\[
\norm{\Phi_k}_E=1,
    \qquad
    \norm{( \KstarOn{\Omega}-\lambda I)\Phi_k }_E
    \longrightarrow0,
\]
and, for every $\delta>0$,
\[
  \norm{\mathbf1_{\mathbb R^d\setminus B(p,\delta)} \nabla\SingleLayerOn{\Omega}  \Phi_k}_{\mathcal X}
    \longrightarrow0.
\]
\end{definition}
Indeed, the argument in the proof of Lemma~\ref{lemma:energy_concentration} shows 
\[
  \nabla\SingleLayerOn{\Omega}[\Phi_k]\rightharpoonup0
\quad\text{in }\mathcal X.
\]
By unitarity, $\Phi_k\rightharpoonup 0$ in $\mathcal D_E$. 
Thus, by the singular Weyl criterion,
\[
  \sigma_{\mathrm{loc}}(\KstarOn{\Omega};p)
  \subseteq \sigma_{\mathrm{ess}}(\KstarOn{\Omega}).
\]

\begin{theorem}[Local spectral transfer]
  \label{thm:local_spectral_transfer}
Let $(\Omega_*,\mathcal F_*)$ be a blow-up model of $\Omega$ at $p\in\bdOmega$
with model operator $A_*$.
Then
\[
  \sigma(A_*)
  \subseteq \sigma_{\mathrm{loc}}(\KstarOn{\Omega};p)
  \subseteq \sigma_{\mathrm{ess}}(\KstarOn{\Omega}).
  \]
In particular, if
$\sigma(A_*)=\left[-\frac12,\frac12\right]$,
then
$
\sigma_{\mathrm{ess}}(\KstarOn{\Omega})
=
\sigma(\KstarOn{\Omega})
=
\left[-1/2,1/2\right].
$
\end{theorem}

\begin{proof}
Fix a sequence of rescaling triples realizing the model.
Write $P_n:=P_{\Omega_n}$ and $A_n:=A_{\Omega_n}$.
Let $\lambda\in\sigma(A_*)$ and choose unit vectors
$f_k\in\mathcal F_*$ such that
\[
    \|(A_*-\lambda I)f_k\|_{\mathcal X}<k^{-1}.
\]
For each $k$, let $f_{n,k}:=P_nf_k$.
By Definition~\ref{def:blow-up-model}, $f_{n,k}\to P_* f_k = f_k$ strongly in $\mathcal X$.
By Proposition~\ref{prop:conv_compressed_output}(i) and Lemma~\ref{lemma:energy_concentration},
we may choose strictly increasing integers $n_k$ such that
\[
  \begin{aligned}
    \|f_{n_k,k}-f_k\|_{\mathcal X} &< k^{-1},\\
    \|(A_{n_k} - \lambda I)f_{n_k,k} - (A_*- \lambda I)f_k\|_{\mathcal X} &< k^{-1},\\
    \bigl\|
        \mathbf1_{\mathbb R^d\setminus B(p,1/k)}
        U_{n_k}^{-1}f_{n_k,k}
    \bigr\|_{\mathcal X} &< k^{-1}.
  \end{aligned}
\]
Let $w_k:=U_{n_k}^{-1}f_{n_k,k}\in\FE$.
By unitarity and the triangle inequality,
\[
  \norm{w_k}_{\mathcal X}\to1,
  \qquad
    \|(A_\Omega-\lambda I)w_k\|_{\mathcal X}
    < 2 k^{-1}.
\]
Define
\[
  \Phi_k:=\frac{(\nabla \SingleLayerOn{\Omega})^{-1} w_k}{\|w_k\|_{\mathcal X}}.
\]
Since $\nabla \SingleLayerOn{\Omega}$ is an isometry and by \eqref{eqn:NP_fieldspace_def},
the preceding estimate gives
\[
    \|\Phi_k\|_E=1,
    \qquad
    \|(\KstarOn{\Omega}-\lambda I)\Phi_k\|_E
    \longrightarrow0.
\]
The third estimate also gives, for every $\delta>0$,
\[
    \|\mathbf1_{\mathbb R^d\setminus B(p,\delta)}
      \nabla \SingleLayerOn{\Omega} \Phi_k\|_{\mathcal X}
    \longrightarrow0.
\]
Thus $\lambda\in \sigma_{\mathrm{loc}}(\KstarOn{\Omega};p)$
by Definition~\ref{def:local_spectrum}.
The remaining inclusion was established above.
\end{proof}

\begin{corollary}\label{cor:spectrum_of_family_of_local_models}
For any family of blow-up models of the same domain $\Omega$, 
possibly at different boundary points, 
the associated model operators $A_\alpha$ satisfy
\[
\overline{\bigcup_\alpha \sigma(A_\alpha)}
\subseteq
\sigma_{\mathrm{ess}}(\KstarOn{\Omega}).
\]
\end{corollary}

\begin{proof}
  The result follows from Theorem~\ref{thm:local_spectral_transfer} and the closedness of the essential spectrum.
\end{proof}

\subsection{Strong convergence of the field projections}
We now give conditions on a sequence of open sets that imply strong convergence of the corresponding field projections. 

\begin{lemma}\label{lemma:geo-criterion}
Let $D_n,D\subseteq\mathbb R^d$ be open sets. 
Suppose that the following conditions hold.
\begin{itemize}
\item[(i)] There is a dense subset $\mathcal C$ of
$\nabla\mathcal H(\partial D)$ such that for every $F\in\mathcal C$
there exist $F_n\in\nabla\mathcal H(\partial D_n)$ with
$F_n\to F$ in $\mathcal X$.
\item[(ii)] For every compact set $K\subseteq\mathbb R^d\setminus\partial D$,
\[
    K\cap\partial D_n=\varnothing
    \qquad\text{for all sufficiently large }n.
\]
\end{itemize}
Then
\[
  P_{D_n}\to P_D
  \qquad \text{strongly on }
  \mathcal X.
\]
\end{lemma}

\begin{proof}
  By \eqref{eqn:field_decomposition},
\[
    \mathcal X=\mathcal G^\perp\oplus\mathcal Z(\partial D)
    \oplus\nabla\mathcal H(\partial D).
\]
Both $P_{D_n}$ and $P_D$ vanish on $\mathcal G^\perp$.
For $\varphi\in C_c^\infty(\mathbb R^d\setminus\partial D)$,
condition~(ii) applied to $\operatorname{supp}\varphi$ gives
$\nabla\varphi\in\mathcal Z(\partial D_n)$ for all sufficiently large $n$.
Hence $P_{D_n}\nabla\varphi=0=P_D\nabla\varphi$ for all such $n$.

For $F\in\mathcal C$, choose $F_n$ as in~(i). Since $P_DF=F$
and $P_{D_n}F_n=F_n$, we have
\[
    \|P_{D_n}F-P_DF\|_{\mathcal X}
    =\|(I-P_{D_n})(F-F_n)\|_{\mathcal X}
    \leq\|F-F_n\|_{\mathcal X}\longrightarrow0.
\]
Thus $P_{D_n}F\to P_DF$ for $F$ in a dense subset of each summand.
Since $\|P_{D_n}\|\leq1$, the convergence holds on all of $\mathcal X$.
\end{proof}

For a locally Lipschitz domain $D\subseteq\mathbb R^d$, bounded or unbounded, 
define
\begin{equation*}
  \mathcal D_c(\partial D)
  :=\left\{\eta\in L^2(\partial D):
  \eta\text{ has compact support},\quad
  \int_{\partial D}\eta\,d\sigma=0
  \text{ if }d=2\right\}.
\end{equation*}
For $\eta\in\mathcal D_c(\partial D)$, define
\begin{equation}
  \label{eqn:single_layer_general_core_def}
  V_\eta(x):=\int_{\partial D}
  \Gamma(x-y)\eta(y)\,d\sigma(y).
\end{equation}

\begin{lemma}
\label{lemma:single-layer-fields-dense}
The space
\[
  \mathcal C(\partial D)
  :=\{\nabla V_\eta:\eta\in\mathcal D_c(\partial D)\}
\]
is dense in $\nabla\mathcal H(\partial D)$.
\end{lemma}

\begin{proof}
Let $\eta\in\mathcal D_c(\partial D)$.
Since $\operatorname{supp}\eta$ is compact, 
the localization argument in the proof of Proposition~\ref{prop:local_H1_estimate} 
gives $V_\eta\in H^1_{\mathrm{loc}}(\mathbb R^d)$.
As in Lemmas~\ref{lemma:singe_layer_and_distributional_source} and~\ref{lemma:core_potential_far_field_estimate},
\[
  \Delta V_\eta=\eta\delta_{\partial D} \text{ in } \mathcal D'(\mathbb R^d),
\qquad
\nabla V_\eta\in\mathcal X. 
\] 
Thus $\mathcal C(\partial D)\subseteq\nabla\mathcal H(\partial D)$.

Let $F\in\nabla\mathcal H(\partial D) \cap\mathcal C(\partial D)^\perp$.
Write $F=\nabla u$ with $u\in\mathcal H(\partial D)$,
taking the $L^6$ representative when $d=3$.
The proof of Lemma~\ref{lemma:energy-trace} applies to $\partial D$, 
since the trace estimate is needed only on the compact support of $\eta$. 
Thus, by orthogonality,
\[
  0=\langle\nabla V_\eta,F\rangle_{\mathcal X}
  =-\int_{\partial D}
  \eta\,\overline{\operatorname{Tr}u}\,d\sigma,
  \qquad \eta\in\mathcal D_c(\partial D).
\]
As in the proof of Theorem~\ref{thm:intrinsic_space_characterization}, 
we may choose a representative of $u$ such that
\[
\operatorname{Tr}u=0
\quad\text{a.e. on }\partial D.
\]
The construction in Lemma~\ref{lemma:compactly_supported_approximation}, 
applied separately to the real and imaginary parts of $u$, 
yields bounded, compactly supported functions $h_k\in H^1(\mathbb R^d)$ such that
\[
\operatorname{Tr} h_k=0\quad\text{a.e. on }\partial D,
\qquad
\nabla h_k\longrightarrow\nabla u\quad\text{in }\mathcal X.
\]
Since $\operatorname{supp} h_k\cap\partial D$ is compact, 
the local approximation argument of Lemma~\ref{lemma:compact-zero-trace} gives $\nabla h_k\in\mathcal Z(\partial D)$. 
By closedness of $\mathcal Z(\partial D)$,
\[
F=\nabla u\in\mathcal Z(\partial D).
\]
Hence $F=0$ by \eqref{eqn:field_decomposition}.
\end{proof}

\begin{theorem}[Strong convergence and spectral approximation]
  \label{thm:convergence_field_spaces_spectral_approximation}
Let $D\subseteq\mathbb R^d$ be a locally Lipschitz domain, bounded or unbounded. Let $D_n\subseteq \mathbb R^d$ be open sets such that for every compact set $K\subseteq\mathbb R^d\setminus\partial D$,
\begin{equation}
  \label{eqn:local_compact_agreement}
K\cap D_n=K\cap D
\qquad\text{for all sufficiently large }n.
\end{equation}
Then
\[
\mathbf 1_{D_n}\longrightarrow\mathbf 1_D
\quad\text{a.e. in }\mathbb R^d
\]
and
\[
P_{D_n}\longrightarrow P_D,
\qquad
A_{D_n}P_{D_n}\longrightarrow A_D P_D
\qquad\text{strongly on }\mathcal X.
\]
Moreover, for every $\lambda\in\sigma(A_D)$,
\[
\operatorname{dist}(\lambda,\sigma(A_{D_n}))
\longrightarrow0.
\]
\end{theorem}

\begin{proof}
  Taking $K=\{x\}$ in \eqref{eqn:local_compact_agreement}, we obtain
\[
    \mathbf{1}_{D_n}(x) \longrightarrow \mathbf{1}_{D}(x)
    \qquad
    \text{for every } x\in\mathbb R^d\setminus\partial D.
\]
Since $D$ is locally Lipschitz, 
we have $\mu(\partial D)=0$,
and hence the convergence holds almost everywhere.

To verify condition (ii) of Lemma~\ref{lemma:geo-criterion},
let $K\subset\mathbb R^d\setminus\partial D$
be compact and choose an open neighborhood $U$ of $K$ such that
\[
    K\subset U\Subset
    \mathbb R^d\setminus\partial D.
\]
Applying \eqref{eqn:local_compact_agreement} to $\overline U$,
we obtain, for all sufficiently large $n$,
\[
U \cap D_n=U\cap D,
\qquad
U\cap \partial D_n=U \cap \partial D=\varnothing,
\]
where the second holds since $U$ is open.
Hence $K\cap\partial D_n=\varnothing$.

By Lemma~\ref{lemma:single-layer-fields-dense}, 
it suffices for (i) to show that for every $\eta\in\mathcal D_c(\partial D)$,
\[
  P_{D_n}\nabla V_\eta\longrightarrow\nabla V_\eta
    \quad\text{strongly in }\mathcal X.
\]
Fix a nonzero $\eta\in\mathcal D_c(\partial D)$ and set
$K:=\operatorname{supp}\eta\subseteq \partial D$.
Since $K$ is compact and $D$ is locally Lipschitz, 
we can take finitely many Lipschitz graph neighborhoods $U_j$ and compact sets $K_j\subseteq K$ such that
\[
K=\bigcup_{j=1}^N K_j,\qquad K_j\Subset U_j.
\]
Let $e_d^{(j)}$ denote the unit vector in the vertical direction of the corresponding graph coordinates, 
oriented toward $D$.

Fix $\varepsilon>0$ sufficiently small that, 
for every $j$,
\[
  K_j+\varepsilon e_d^{(j)}\subseteq D,
\qquad
K_j-\varepsilon e_d^{(j)}\subseteq\mathbb R^d\setminus\overline D.
\]
By~\eqref{eqn:local_compact_agreement},
for all sufficiently large $n$,
\[
K_j+\varepsilon e_d^{(j)}\subseteq D_n,
\qquad
(K_j-\varepsilon e_d^{(j)})\cap D_n=\varnothing.
\]
Thus, for each $y\in K_j$, there exists $t_y\in[-\varepsilon,\varepsilon]$ such that $y+t_ye_d^{(j)}\in\partial D_n$.

Let $\psi_n\in C_c^\infty(\mathbb R^d\setminus\partial D_n)$
and extend it by zero to $\mathbb R^d$.
Then
\[
\begin{aligned}
|\psi_n(y)|^2
&=\left|\int_{t_y}^{0}
\nabla\psi_n(y+te_d^{(j)})\cdot e_d^{(j)}\,dt\right|^2\\
&\leq\varepsilon\int_{-\varepsilon}^{\varepsilon}
|\nabla\psi_n(y+te_d^{(j)})|^2\,dt,
\qquad 
y\in K_j,
\end{aligned}
\]
since $\psi_n(y+t_ye_d^{(j)})=0$.
In the local graph coordinates, 
write $y=(y',g_j(y'))$ for $y\in K_j$ and set $\pi_j(y)=y'$. 
Integrating over $K_j$, we obtain
\[
\begin{aligned}
\int_{K_j}|\psi_n(y)|^2\,d\sigma(y)
&\leq\varepsilon\int_{\pi_j(K_j)}
\int_{g_j(y')-\varepsilon}^{g_j(y')+\varepsilon}
|\nabla\psi_n(y',x_d)|^2
\sqrt{1+|\nabla g_j(y')|^2}\,dx_d\,dy'\\
&\leq\varepsilon C_j\int_{\mathbb R^{d-1}}\int_{\mathbb R}
|\nabla\psi_n(y',x_d)|^2\,dx_d\,dy'\\
&=\varepsilon C_j\|\nabla\psi_n\|_{\mathcal X}^2,
\end{aligned}
\]
since $g_j$ is Lipschitz.
Summing over $j$ yields
\[
\|\psi_n\|_{L^2(K)}
\leq \varepsilon^{1/2} C_K \|\nabla\psi_n\|_{\mathcal X},
\]
where $C_K$ is independent of $n$ and $\varepsilon$.

Since $\Delta V_\eta=\eta\delta_{\partial D}$, we have
\[
|\langle\nabla V_\eta,\nabla\psi_n\rangle_{\mathcal X}|
=\left|\int_K\eta\overline{\psi_n}\,d\sigma\right|
\leq\varepsilon^{1/2}C_K
\|\eta\|_{L^2(K)}\|\nabla\psi_n\|_{\mathcal X}.
\]
By density, the same estimate holds with $\nabla\psi_n$ replaced by any $G\in\mathcal Z(\partial D_n)$. 
Since $\nabla V_\eta\in\mathcal G$, 
\eqref{eqn:field_decomposition} gives
\[
G_n:=(I-P_{D_n})\nabla V_\eta\in\mathcal Z(\partial D_n).
\]
Hence
\[
\|G_n\|_{\mathcal X}^2
=\langle\nabla V_\eta,G_n\rangle_{\mathcal X}
\leq\varepsilon^{1/2}C_K
\|\eta\|_{L^2(K)}\|G_n\|_{\mathcal X},
\]
and therefore
\[
\limsup_{n\to\infty}
\|(I-P_{D_n})\nabla V_\eta\|_{\mathcal X}
\leq\varepsilon^{1/2}C_K\|\eta\|_{L^2(K)}.
\]
Letting $\varepsilon\to0$ proves (i).

Lemma~\ref{lemma:geo-criterion} now gives $P_{D_n}\to P_D$ strongly on $\mathcal X$. 
Applying Proposition~\ref{prop:conv_compressed_output} (i) with $F_n=P_{D_n}H$ and $\lambda=0$ gives
\[
A_{D_n}P_{D_n}H\longrightarrow A_DP_DH
\]
for every $H\in\mathcal X$.
The last assertion follows from Proposition~\ref{prop:conv_compressed_output}(ii).
\end{proof}

\begin{remark}
Suppose that $\mu(\partial D)=0$. 
Condition \eqref{eqn:local_compact_agreement} is equivalent 
to condition (ii) of Lemma~\ref{lemma:geo-criterion} together with
\[
\mathbf1_{D_n}\longrightarrow\mathbf1_D
\quad\text{a.e. in }\mathbb R^d.
\]
One direction is given in the proof of Theorem~\ref{thm:convergence_field_spaces_spectral_approximation}. 
Conversely,
let $B$ be an open ball with $\overline B\subset\mathbb R^d\setminus\partial D$. 
By condition (ii), $B\cap\partial D_n=\varnothing$ for all sufficiently large $n$. 
Since $B$ is connected, both $\mathbf1_{D_n}$ and $\mathbf1_D$ are then constant on $B$. 
As $\mu(B)>0$, we may choose $x_0\in B$ at which $\mathbf1_{D_n}(x_0)\to\mathbf1_D(x_0)$. 
Since these functions take values in $\{0,1\}$, 
they eventually agree at $x_0$ and hence throughout $B$.
Covering any compact set $K\subset \mathbb R^d\setminus \partial D$ by finitely many such balls 
 yields \eqref{eqn:local_compact_agreement}.

\end{remark}

\begin{corollary}[Geometric criterion for a blow-up model]
  \label{cor:geometric_criterion_for_blow_up_models}
Let $\Omega_n$ be the rescaled domains associated with a sequence of rescaling triples at $p\in\bdOmega$,
and let $\Omega_*$ be a locally Lipschitz domain.
If $\Omega_n$ and $\Omega_*$ satisfy \eqref{eqn:local_compact_agreement}, 
then the pair 
\[ \left(\Omega_*, \nabla\mathcal H(\bdOmega_*) \right) \]
is a blow-up model of $\Omega$ at $p$ with model operator $A_{\Omega_*}$.
In particular,
\[
\sigma(A_{\Omega_*})
\subseteq\sigma_{\mathrm{loc}}(\KstarOn{\Omega};p)
\subseteq\sigma_{\mathrm{ess}}(\KstarOn{\Omega}).
\]
\end{corollary}
\begin{proof}
Theorem~\ref{thm:convergence_field_spaces_spectral_approximation} yields both convergence conditions in Definition~\ref{def:blow-up-model}. 
The spectral inclusions follow from Theorem~\ref{thm:local_spectral_transfer}.

\end{proof}

\section{Applications of spectral transfer}
\label{sec:application}
In this section, 
we apply the local spectral transfer principle to the NP operator $\mathcal K_{\bdOmega}^*$. 
The model domains considered here are half-spaces in dimensions two and three, planar wedges, and infinite strips in the plane.

Since all these domains are locally Lipschitz, 
it suffices by Corollary~\ref{cor:geometric_criterion_for_blow_up_models} to find a sequence of rescaling triples at $p\in\bdOmega$ such that the associated rescaled domains $\Omega_n$ and the model domain $\Omega_*$ satisfy \eqref{eqn:local_compact_agreement}.

\subsection{The half-space model}

Throughout this subsection, let $\Omega_*$ be the upper half-space
\[
    \Omega_* := \{x \in \mathbb{R}^d : x_d > 0\}.
\]

\begin{lemma}
  \label{lemma:half-space-spectrum}
We have
\[
    A_{\Omega_*} = 0,
    \qquad
    \sigma(A_{\Omega_*}) = \{0\}.
\]
\end{lemma}

\begin{proof}
Let $Q$ denote the reflection across $\partial\Omega_*$, that is, $ Q(x',x_d)=(x',-x_d)$.

Since $Qy=y$ for every $y\in\partial\Omega_*$ and $\Gamma$ is radial,
we have
\[
    \Gamma(Qx-y)
    = \Gamma(Q(x-y))
    = \Gamma(x-y),
    \qquad
    x\in\mathbb{R}^d\setminus\partial\Omega_*,
    \quad y\in\partial\Omega_*.
\]
Thus, for every $\eta\in\mathcal D_c(\partial\Omega_*)$,
the single-layer potential $V_\eta$ satisfies
\[
    V_\eta(Qx)=V_\eta(x),
    \qquad
    \nabla V_\eta(Qx)=Q\nabla V_\eta(x).
\]
By Lemma~\ref{lemma:single-layer-fields-dense}, 
the latter identity extends by density to
every $F\in\nabla\mathcal H(\partial\Omega_*)$, so that
\[
    F(Qx)=QF(x)
    \qquad \text{a.e. in }\mathbb{R}^d.
\]
Since $Q\Omega_*=\mathbb R^d\setminus\overline{\Omega_*}$ and $Q$ is orthogonal, 
 a change of variables gives
\begin{align*}
    \langle A_{\Omega_*}F,F\rangle_{\mathcal X}
    &= \frac12\left(
        \int_{\mathbb{R}^d\setminus\overline{\Omega_*}} |F|^2\,dx
        - \int_{\Omega_*} |F|^2\,dx
    \right) \\
    &= \frac12\int_{\Omega_*}
        \bigl(|F(Qx)|^2-|F(x)|^2\bigr)\,dx \\
    &= 0.
\end{align*}
Hence $A_{\Omega_*}=0$ by the polarization identity.

Finally, for any nonzero $\eta\in\mathcal D_c(\partial\Omega_*)$,
the distributional identity
$\Delta V_\eta=\eta\delta_{\partial\Omega_*}$
established in the proof of Lemma~\ref{lemma:single-layer-fields-dense} implies that
$\nabla V_\eta\ne 0$.
Hence $\nabla\mathcal H(\partial\Omega_*)\ne\{0\}$
and $\sigma(A_{\Omega_*})=\{0\}$.

\end{proof}

We now show that allowing the centers of rescaling to move yields 
a half-space model at every point in the closure of the regular part of the boundary.

\begin{proposition}\label{prop:np-local-lipschtz-spectrum}
For every $p\in\overline{(\partial\Omega)_{\mathrm{reg}}}$,
the pair $(\Omega_*,\nabla\mathcal H(\partial\Omega_*))$
is a blow-up model of $\Omega$ at $p$.
In particular,
\[
    0\in\sigma_{\mathrm{loc}}
    (\mathcal K_{\partial\Omega}^*;p).
\]
\end{proposition}

\begin{proof}
Since Lipschitz functions are differentiable almost everywhere,
we may choose a sequence $\{c_n\}\subseteq(\partial\Omega)_{\rm reg}$
converging to $p$ such that $\partial\Omega$ is differentiable
at each $c_n$.

Let $\nu_n$ denote the inward unit normal at $c_n$ and choose
$R_n\in SO(d)$ such that
\[
    R_n\nu_n=e_d.
\]
By differentiability at $c_n$, we have
\[
    (x-c_n)\cdot\nu_n=o(|x-c_n|),
    \qquad x\in\partial\Omega,\quad x\to c_n.
\]
In the rescaled coordinates $z=r^{-1}R_n(x-c_n)$,
we have
\[
    z_d
    = z\cdot e_d
    = z\cdot R_n\nu_n
    = \frac{(x-c_n)\cdot\nu_n}{r}.
\]
For each $n\geq 2$, choose $\delta_n>0$ such that
\[
    |(x-c_n)\cdot\nu_n|
    \leq \frac{1}{n^2}|x-c_n|,
    \qquad x\in\partial\Omega\cap B(c_n,\delta_n).
\]
Since $\nu_n$ is the inward unit normal at $c_n$,
we may choose $0<r_n<\min\{1/n,\delta_n/n\}$ such that
\[
    c_n+r_n\nu_n\in\Omega,
    \qquad
    c_n-r_n\nu_n\in\mathbb{R}^d\setminus\overline{\Omega}.
\]

Let $\Omega_n$ be the rescaled domain associated with
the triple $(c_n,r_n,R_n)$.
For $z\in B_n\cap\partial\Omega_n$, we have
$x=c_n+r_nR_n^{-1}z\in\partial\Omega\cap B(c_n,\delta_n)$,
and hence
\[
    |z_d|
    = \frac{|(x-c_n)\cdot\nu_n|}{r_n}
    \leq \frac{|x-c_n|}{n^2r_n}
    = \frac{|z|}{n^2}
    < \frac1n.
\]
Thus,
\[
    B_n\cap\partial\Omega_n
    \subseteq \{z:|z_d|<1/n\}.
\]
Since $R_n\nu_n=e_d$, we also have
\[
    e_d\in\Omega_n,
    \qquad
    -e_d\in\mathbb{R}^d\setminus\overline{\Omega_n}.
\]

The sets $B_n\cap\{z_d\geq 1/n\}$ and
$B_n\cap\{z_d\leq -1/n\}$ are connected,
disjoint from $\partial\Omega_n$, and contain
$e_d$ and $-e_d$, respectively.
It follows that
\[
    B_n\cap\{z_d>1/n\}
    \subseteq B_n\cap\Omega_n
    \subseteq B_n\cap\{z_d>-1/n\}.
\]

Let $K\subseteq\mathbb R^d\setminus\partial\Omega_*$
be compact. For all sufficiently large $n$, we have
\[
    K\subseteq B_n,
    \qquad
    \operatorname{dist}(K,\partial\Omega_*)>1/n.
\]
The preceding inclusions therefore imply
\[
    K\cap\Omega_n=K\cap\Omega_*.
\]
Thus \eqref{eqn:local_compact_agreement} holds,
and the assertion follows from Corollary~\ref{cor:geometric_criterion_for_blow_up_models}
and Lemma~\ref{lemma:half-space-spectrum}.
\end{proof}

\subsection{The wedge model}
\label{subsec:np-wedge}
Throughout this subsection, let $\Omega_*$ be the planar wedge
\[
    \Omega_*
    := \{r(\cos\theta,\sin\theta): r>0,\ 0<\theta<\alpha\},
    \qquad 0<\alpha<2\pi.
\]

Perfekt and Putinar~\cite[Theorem 3]{PerfektPutinar2017} computed the NP spectrum for a bounded M\"obius image of the wedge $\Omega_*$.
By Proposition~\ref{prop:identify_classical_theory}, \eqref{eqn:NP_fieldspace_def}, 
and the conformal invariance of the interior and exterior energies, 
their result yields the following in our normalization.
See also~\cite{KangLimYu2017} for the intersecting disks.
\begin{lemma}\label{lemma:wedge-spectrum}
We have
\[
    \sigma(A_{\Omega_*})=[-b_\alpha,b_\alpha],
    \qquad
    b_\alpha:=\frac12\left|1-\frac{\alpha}{\pi}\right|.
\]
\end{lemma}

\begin{proposition}\label{prop:np-corner-spectrum}
Suppose that $\Omega\subseteq\mathbb R^2$ has a corner of interior
angle $\alpha$ at $p\in\partial\Omega$, formed by two regular $C^1$ arcs.
Then $(\Omega_*,\nabla\mathcal H(\partial\Omega_*))$ is a blow-up model
of $\Omega$ at $p$. In particular,
\[
    [-b_\alpha,b_\alpha]\subseteq
    \sigma_{\mathrm{loc}}(\mathcal K_{\partial\Omega}^*;p).
\]
\end{proposition}

\begin{proof}
Without loss of generality, assume that $p=0$ and that the
tangent rays of the two boundary arcs bound $\Omega_*$ on
the interior side of $\Omega$.

Since both arcs are $C^1$, 
each deviates from its tangent ray by $o(|x|)$ as $x\to 0$.
Thus, the rescaled domains $\Omega_n=n\Omega$ associated with the triples
$(0,n^{-1},I)$ agree with $\Omega_*$ eventually on every compact
subset of $\mathbb R^2\setminus\partial\Omega_*$.
Thus \eqref{eqn:local_compact_agreement} holds, 
and the assertion follows
from Corollary~\ref{cor:geometric_criterion_for_blow_up_models} 
and Lemma~\ref{lemma:wedge-spectrum}.

\end{proof}

\subsection{Planar cusps}

Throughout this subsection, let $\Omega_*$ be the infinite strip
\[
    \Omega_*=\mathbb R\times(0,q),\qquad q>0.
\]
Following the Fourier calculation for two parallel lines in Jung and Lim~\cite{JungLim2023}, 
we compute the spectrum of the compression $A_{\Omega_*}$ directly.

\begin{lemma}\label{lemma:infinite-strip-spectrum}
We have $\sigma(A_{\Omega_*})=[-1/2,1/2]$.
\end{lemma}

\begin{proof}
Write $(s,t)\in\mathbb R^2$ and take the Fourier transform in $s$ with
the convention
\[
 \widehat u(\xi,t)=\frac{1}{\sqrt{2\pi}}\int_{\mathbb R}
       u(s,t)e^{-is\xi}\,ds,\qquad
 u(s,t)=\frac{1}{\sqrt{2\pi}}\int_{\mathbb R}
       \widehat u(\xi,t)e^{is\xi}\,d\xi.
\]
On the lines $t=0,q$, choose densities $\varphi_0$ and $\varphi_q$
whose Fourier transforms satisfy
\[
 f_0:=\widehat{\varphi_0},
 \quad
 f_q:=\widehat{\varphi_q},
 \qquad
 f:=(f_0,f_q)^T\in C_c^\infty(\mathbb R\setminus\{0\};\mathbb C^2).
\]
The corresponding single-layer potential is
\[
 u_f(s,t)=\int_{\mathbb R}\Gamma(s-y,t)\varphi_0(y)\,dy
          +\int_{\mathbb R}\Gamma(s-y,t-q)\varphi_q(y)\,dy.
\]
Since $f$ vanishes near the origin, the convolution formula in $s$ implies that $\widehat u_f$ vanishes near $\xi=0$.
Since $\Delta\Gamma=\delta_0$,
\[
 (\partial_t^2-\xi^2)\widehat u_f
      =f_0(\xi)\delta_0(t)+f_q(\xi)\delta_q(t).
\]
For each $\xi\ne0$, the unique solution in $\mathcal S'(\mathbb R)$ is
\[
 \widehat u_f(\xi,t)=-\frac{f_0(\xi)e^{-|\xi||t|}
        +f_q(\xi)e^{-|\xi||t-q|}}{2|\xi|}.
\]

Since $f$ is compactly supported away from the origin, the above formula and Plancherel’s theorem yield $u_f\in H^1(\mathbb R^2)$.
Since $u_f$ is harmonic off the two lines, we have
\[
    F_f:=\nabla u_f\in\nabla\mathcal H(\partial\Omega_*).
\]

As both boundary lines are horizontal, 
we consider the vertical component of $F_f$.
Differentiation gives
\[
    \partial_t\widehat u_f(0\pm)
    =\frac12(\pm f_0-e^{-q|\xi|}f_q),
    \qquad
    \partial_t\widehat u_f(q\pm)
    =\frac12(e^{-q|\xi|}f_0\pm f_q).
\]
Writing $[v]_a:=v(a+)-v(a-)$, we have
$[\partial_t\widehat u_f]_a=f_a$ ($a=0,q$).
Since $s_{\Omega_*}$ equals $-1$ inside the strip and $1$ outside,
the jumps of the vertical component of
$\frac12s_{\Omega_*}F_f$ in the positive $t$-direction are given in Fourier variables by
\[
    \frac12
    \begin{pmatrix}
        [s_{\Omega_*}\partial_t\widehat u_f]_0\\
        [s_{\Omega_*}\partial_t\widehat u_f]_q
    \end{pmatrix}
    =\frac{e^{-q|\xi|}}2
    \begin{pmatrix}f_q\\f_0\end{pmatrix}
    =M(\xi)f(\xi),
    \qquad
    M(\xi):=\frac{e^{-q|\xi|}}2
    \begin{pmatrix}0&1\\1&0\end{pmatrix}.
\]

Since $Mf\in C_c^\infty(\mathbb R\setminus\{0\};\mathbb C^2)$,
we have $F_{Mf}\in\nabla\mathcal H(\partial\Omega_*)$.
The fields $\frac12s_{\Omega_*}F_f$ and $F_{Mf}$
are divergence-free off the two lines and 
have identical jumps in their normal components.
Consequently,
$\frac12s_{\Omega_*}F_f - F_{Mf}$ is divergence-free in
$\mathcal D'(\mathbb R^2)$ and hence orthogonal to $\mathcal G$.
Applying $P_{\Omega_*}$ yields
\[
    A_{\Omega_*}F_f
    =\frac12 P_{\Omega_*}M_{s_{\Omega_*}}F_f
    =F_{Mf}.
\]

We now construct approximate eigenvectors.
Set
\[
    m(\xi):=\frac12 e^{-q|\xi|}.
\]
Fix $\xi_0>0$ and choose nonzero
$g_n\in C_c^\infty((0,\infty))$ supported in
$(\xi_0-1/n,\xi_0+1/n)$ and extended by zero to $\mathbb R$.
Let $f_n:=(g_n,g_n)^\top$.
Since $M(\xi)f_n(\xi)=m(\xi)f_n(\xi)$ and $\widehat u_{mf_n}=m\widehat u_{f_n}$, 
we have
\[
    A_{\Omega_*}F_{f_n}=F_{mf_n},
    \qquad
    \widehat{A_{\Omega_*}F_{f_n}}(\xi,t)
    =m(\xi)\widehat F_{f_n}(\xi,t).
\]
Since $[\partial_t\widehat u_{f_n}]_0=g_n\neq 0$,
we have $F_{f_n}\neq 0$.
By Plancherel's theorem and the support of $g_n$,
\[
    \frac{\|(A_{\Omega_*}-m(\xi_0)I)F_{f_n}\|_{\mathcal X}}
         {\|F_{f_n}\|_{\mathcal X}}
    \leq
    \sup_{|\xi-\xi_0|<1/n}
    |m(\xi)-m(\xi_0)|
    \longrightarrow 0.
\]
Thus $m(\xi_0)\in\sigma(A_{\Omega_*})$.
Taking $f_n=(g_n,-g_n)^\top$ instead, 
the same argument yields $-m(\xi_0)\in\sigma(A_{\Omega_*})$.

Since $\xi_0>0$ is arbitrary and the spectrum is closed,
we obtain
\[
    [-1/2,1/2]\subseteq\sigma(A_{\Omega_*}).
\]
The reverse inclusion follows from self-adjointness
and $\|A_{\Omega_*}\|\leq 1/2$.
\end{proof}

\begin{theorem}
  \label{thm:np-cusp-spectrum}
Suppose that $\Omega\subseteq\mathbb R^2$ has a cusp of
interior angle zero at $p\in\partial\Omega$, formed by two
regular $C^1$ arcs.
Then $(\Omega_*,\nabla\mathcal H(\partial\Omega_*))$
is a blow-up model of $\Omega$ at $p$ for every $q>0$.
Moreover,
\[
    \sigma_{\mathrm{loc}}(\mathcal K_{\partial\Omega}^*;p)
    =\sigma_{\mathrm{ess}}(\mathcal K_{\partial\Omega}^*)
    =\sigma(\mathcal K_{\partial\Omega}^*)
    =[-1/2,1/2].
\]
\end{theorem}

\begin{proof}
Without loss of generality, assume that $p=0$ and that
the common tangent ray is the positive $x$-axis.
Then $\Omega$ is locally given by
\[
    0<x<\delta,\qquad a(x)<y<b(x),
\]
where $a,b\in C^1([0,\delta))$ satisfy
\[
    a(0)=b(0)=a'(0)=b'(0)=0,
    \qquad a(x)<b(x)\quad(0<x<\delta).
\]

Fix $q>0$ and let $x_n\to 0 $ in $(0,\delta)$.
Choose the rescaling triples $(c_n,r_n,R_n)$ by
\[
   c_n=(x_n,a(x_n)),\qquad
   r_n=\frac{b(x_n)-a(x_n)}{q},\qquad R_n=I.
\]
Since $a'(0)=b'(0)=0$, we have $r_n=o(x_n)$ and hence $x_n/r_n\to\infty$.
Thus on every fixed bounded set the rescaled domain $\Omega_n$
is eventually given by
\[
   \frac{a(x_n+r_ns)-a(x_n)}{r_n}
   <t<
   q+\frac{b(x_n+r_ns)-b(x_n)}{r_n}.
\]
By the mean value theorem,
\[
    \frac{a(x_n+r_ns)-a(x_n)}{r_n}
    = a'(\xi_{n,s})s,
\]
where $\xi_{n,s}$ lies between $x_n$ and $x_n+r_ns$, and similarly for $b$.
Since $a'(0)=b'(0)=0$ and both derivatives are continuous at zero, 
both difference quotients tend to zero uniformly for bounded $s$.
Each compact set disjoint from the two boundaries stays a positive distance from them, 
so \eqref{eqn:local_compact_agreement} holds.
Corollary~\ref{cor:geometric_criterion_for_blow_up_models} 
and Lemma~\ref{lemma:infinite-strip-spectrum} give
\[
 [-1/2,1/2]\subseteq\sigma_{\mathrm{loc}}(\mathcal K_{\partial\Omega}^*;p)
 \subseteq\sigma_{\mathrm{ess}}(\mathcal K_{\partial\Omega}^*)
 \subseteq\sigma(\mathcal K_{\partial\Omega}^*)\subseteq[-1/2,1/2],
\]
where the last inclusion follows from Corollary~\ref{cor:self-adjointness_and_jump_relations_in_the_energy_space}.

\end{proof}

\section{Conclusion}
\label{sec:conclusion}

In this paper, we have established a local spectral transfer principle for the Neumann--Poincar\'e operator.
It states that every spectral point of a blow-up model belongs to the essential spectrum of the original operator.
The corresponding singular Weyl sequences can be constructed with field energy concentrating at the prescribed boundary point.

The underlying field representation extends the energy formulation of the NP operator beyond Lipschitz domains
and provides a common framework for comparing operators on different domains under rescaling.

One of the main observations is that the geometry captured
by rescaling depends crucially on the choice of centers and
scales.
At a planar cusp of interior angle zero formed by two regular $C^1$ arcs, 
dilations about the tip lead to two coincident limiting rays.
By moving the centers along one of the boundary arcs and rescaling by the gap between them, 
we obtain an infinite strip instead.
This simple change of perspective shows that the essential
spectrum of the NP operator is $[-1/2,1/2]$.

For smooth boundaries, 
zero is classically known as the only possible accumulation point of the NP eigenvalues by compactness.
The freedom to move the centers of rescaling provides 
a local geometric interpretation of this spectral value through the half-space model, 
even at boundary points where no tangent plane exists.

We conclude with a few remarks on the formulation of blow-up models.

\paragraph{Dependence on the center and scale.}
A single boundary point $p$ may admit different blow-up models.
At a planar corner $p$, rescaling about the vertex yields a wedge.
If the centers $c_n\to p$ along one of the two arcs and $r_n=o(|c_n-p|)$, 
the rescaled domains approach a half-plane after a rigid motion (Propositions~\ref{prop:np-corner-spectrum} and~\ref{prop:np-local-lipschtz-spectrum}).
Theorem~\ref{thm:local_spectral_transfer} applies to both models.

\paragraph{The role of the two convergence conditions.}
The two convergence conditions in Definition~\ref{def:blow-up-model}
determine different parts of the model operator.
The characteristic functions determine the limiting multiplier,
while the field projections determine the space on which it is compressed.
As Example~\ref{example:slit_in_blowup_limit} shows, 
convergence of the former alone does not imply strong convergence of the latter.

\paragraph{The limiting domain and the limiting field space.}
The almost everywhere limit of the characteristic functions
determines $\Omega_*$ only up to a set of Lebesgue measure zero.
However, as Example~\ref{example:slit_in_blowup_limit} shows, 
removing a set of measure zero may change the space $\nabla\mathcal H(\bdOmega_*)$.
This explains why $\mathcal F_*$ is specified separately in Definition~\ref{def:blow-up-model}.

\medskip
\noindent\textbf{Use of AI.}
The author used ChatGPT (OpenAI) to explore proof strategies, 
construct the counterexample in Example~\ref{example:slit_in_blowup_limit}, 
check mathematical arguments, and improve the exposition.
The author takes full responsibility for the content of this paper.

\printbibliography

\end{document}